\documentclass[final,hidelinks,onefignum,onetabnum]{siamart250211}

\usepackage{amsfonts,amssymb,mathtools,booktabs,graphicx,microtype,xurl}
\newsiamremark{remark}{Remark}

\newcommand{\R}{\mathbb{R}}
\newcommand{\N}{\mathbb{N}}
\newcommand{\Hh}{\mathcal{H}}
\newcommand{\Acal}{\mathcal{A}}
\newcommand{\Bcal}{\mathcal{B}}
\newcommand{\Ecal}{\mathcal{E}}
\newcommand{\Kcal}{\mathcal{K}}
\newcommand{\Lcal}{\mathcal{L}}
\newcommand{\Scal}{\mathcal{S}}
\newcommand{\Vcal}{\mathcal{V}}
\newcommand{\Zcal}{\mathcal{Z}}
\newcommand{\Tb}{\underline{T}_k}
\newcommand{\norm}[1]{\left\lVert #1 \right\rVert}
\newcommand{\ip}[2]{\left\langle #1, #2 \right\rangle}
\newcommand{\eps}{\varepsilon}
\DeclareMathOperator{\spec}{spec}
\DeclareMathOperator{\dist}{dist}
\DeclareMathOperator{\ran}{range}
\DeclareMathOperator{\rank}{rank}
\DeclareMathOperator{\col}{col}
\DeclareMathOperator{\diag}{diag}
\DeclareMathOperator{\tridiag}{tridiag}
\DeclareMathOperator{\triu}{triu}
\DeclareMathOperator{\tr}{tr}

\newcommand{\TheTitle}{Two-Sided Bounds on Minimal Lifted Backward Errors and Bright--Dark Geometry of Lanczos Ghost Clusters}
\newcommand{\TheShortTitle}{Minimal lifted backward errors and Lanczos ghost clusters}
\newcommand{\TheAuthors}{A. V. Knyazev}

\headers{\TheShortTitle}{\TheAuthors}

\title{\TheTitle}

\author{Andrew V. Knyazev\thanks{Department of Mathematical and Statistical Sciences, University of Colorado Denver, Denver, CO 80217-3364, USA (\email{andrew.knyazev@ucdenver.edu}).}}

\ifpdf
\hypersetup{
  pdftitle={\TheTitle},
  pdfauthor={Andrew V. Knyazev}
}
\fi

\begin{document}

\maketitle

\begin{abstract}
Classical backward error analysis interprets a computed output as exact output on a slightly perturbed problem. For unreorthogonalized symmetric Lanczos on a nonzero real symmetric matrix, this fails once orthogonality collapses or steps reach the matrix dimension, even as clustered ``ghost'' Ritz values yield accurate approximations. We~embed finite-precision runs in a Hilbert space of identical physical sheets whose fixed self-adjoint core preserves the spectrum identically, while rounding errors enter through a bounded self-adjoint perturbation. Using Davis's norm-minimal symmetric completion, we construct a finite-rank realization minimizing the perturbation norm for the specified stacked frame with run-independent observation, improving on zero-block perturbations, and characterize when this fixed-frame minimum supports coupled continuous-spectrum realizations from prescribed tail densities (full width under finite endpoint inverse moments) with non-terminating continuation. Model-independent Krylov singular-value and minimal-polynomial floors certify run-specific near-optimality over all lifts and ensure strict positivity once steps reach the distinct eigenvalue count. Mapping a converged lifted cluster back places it near a subspace of rank at most the multiplicity, separating visible from canceling directions; leading singular vectors recover excited directions with accuracy set by cluster leakage rather than small ghost norms. On~the constructive lift, sheet-shift symmetry proves conditional sheet saturation, squared-norm conservation, and uniform singular-value amplification under small localization and tail defects, excluding total cancellation and separating ghosts from excited multiplicity. These results extend to variable-block Lanczos with conditional multi-sheet saturation; experiments confirm certified tightness, precision scaling, and ghost geometry.
\end{abstract}

\begin{keywords}
Lanczos algorithm, finite-precision arithmetic, backward error analysis, ghost eigenvalues, ghost eigenvectors, Ritz vectors, operator dilation, subspace angles
\end{keywords}

\begin{MSCcodes}
65F15, 65G50, 15A18, 15A42, 47A20, 47B36
\end{MSCcodes}

\section{Introduction}\label{sec:intro}
A central theme of numerical linear algebra, described by Wilkinson \cite[p.~554]{Wilkinson1971} and systematized by Higham \cite[Section~1.5, pp.~6--7]{Higham2002}, is \emph{backward error analysis}: interpreting a computed output as the \emph{exact} result of the same algorithm on a slightly perturbed problem so exact perturbation theory and problem conditioning deliver forward accuracy and structural insight directly.

For the unreorthogonalized symmetric Lanczos algorithm on an arbitrary nonzero real symmetric matrix $A=A^T\in\R^{N\times N}$, this paradigm meets a classical obstacle. Let~$\lambda_1<\dots<\lambda_s$ ($1\le s\le N$) be the distinct eigenvalues of $A$, with orthogonal spectral projections $\Pi_1,\dots,\Pi_s$ ($\sum_{i=1}^s\Pi_i=I_N$, $m_i:=\rank\Pi_i\ge 1$), eigenspaces $\Vcal_i:=\ran\Pi_i$, spectral decomposition $A=\sum_{i=1}^s\lambda_i\Pi_i$, local gaps $g_i:=\min_{\ell\ne i}|\lambda_\ell-\lambda_i|$, and global gap $g:=\min_i g_i$ ($g_1=g=+\infty$ if $s=1$). Across $k$ nonterminated steps, let $Q=[q_1,\dots,q_{k+1}]\in\R^{N\times(k+1)}$ hold the unit-norm normalizations $q_j:=\widehat q_j/\norm{\widehat q_j}_2$ of the nonzero stored Lanczos vectors $\widehat q_j$, and let $T_j$ ($1\le j\le k$) be the recorded symmetric tridiagonal matrix with internal off-diagonals $\beta_1,\dots,\beta_{j-1}>0$ and trailing off-diagonal $\beta_j>0$ in $\underline{T}_j$ ($\beta_k$ being the final recorded off-diagonal). From Paige's local Gram relations \cite[eqs.~(15)--(23)]{Paige1976} and spectral analysis \cite[Theorem~3.1 (p.~246) and p.~256]{Paige1980} (cf.\ \cite[Section~4.2, p.~508]{MeurantStrakos2006}), orthogonality loss in converged Ritz directions typically collapses orthogonality in $Q$, allowing continuation past $s$ and $N$ with duplicate \emph{ghost} Ritz values. Yet $(T_k,Q)$ cannot be exact Lanczos output of \emph{any} $A+\delta A$ on $\R^N$ once orthogonality fails or $k\ge N$.

We embed finite-horizon realizations inside a single Hilbert space of identical physical sheets whose core operator depends only on $A$. With $\ell^2(\N)$ ($\N:=\{1,2,\dots\}$) and identity $I_{\ell^2}$, fix
\begin{equation}\label{eq:intro-core}
  \Hh_0 := \ell^2(\N)\otimes\R^N, \qquad \Acal_0 := I_{\ell^2}\otimes A = \sum_{i=1}^s \lambda_i E_i^{(0)}, \qquad E_i^{(0)} := I_{\ell^2}\otimes\Pi_i,
\end{equation}
extending the finite setup of \cite[Sections~5.1 and 5.3--5.4, eqs.~(5.5)--(5.6), and Theorem~5.7]{Chen2026}. The core $\Acal_0$ preserves $\spec(A)$ identically while assigning infinite multiplicity to every $\lambda_i$. We construct a lifted start $\phi_1$ depending only on $q_1$ and a bounded observation map $D:\Hh_0\to\R^N$ depending only on $N$ and $k$ that obeys \emph{exact core eigenspace alignment}, $DE_i^{(0)}=\Pi_i D$ ($1\le i\le s$, equivalently $D\Acal_0=AD$). All rounding errors of a $k$-step trajectory enter through a run-dependent bounded self-adjoint perturbation $\Bcal=\Bcal^*$ ($\norm{\Bcal}\le 1$) in the perturbed core operator
\begin{equation}\label{eq:intro-pert}
  \Acal = \Acal_0 + \alpha\Bcal, \qquad \alpha\ge 0,
\end{equation}
confining $\spec(\Acal)$ to $\Lambda_\alpha:=\bigcup_{i=1}^s[\lambda_i-\alpha,\lambda_i+\alpha]$, whose exact orthonormal Lanczos process from $\phi_1$ produces $T_k$ and the first $k+1$ orthonormal lifted vectors $\Phi_+=[\phi_1,\dots,\phi_{k+1}]$ with $D\Phi_+=Q$.

Related analyses span several paradigms \cite[Chapter~13]{Parlett1998}, \cite[Section~4]{MeurantStrakos2006}. Paige~\cite[Theorem~2.1]{Paige2009} embedded arbitrary unit-norm sequences into orthogonal matrices and \cite[Corollary~3.2]{Paige2010} realized $(T_k,Q)$ inside an $(N+k)\times(N+k)$ augmented matrix without a fixed $I_\ell\otimes A$ core confining $\spec$ to $\Lambda_\alpha$. Greenbaum \cite[Theorem~1$'$, eqs.~(7.31), (8.21)]{Greenbaum1989} realized $T_k$ for a larger run-dependent clustered matrix, and \v{S}imonov\'a and Tich\'y \cite[Abstract]{SimonovaTichy2025} extended that continuation to block Lanczos under sufficient conditions. Under spectral regularity, Chen and Trogdon \cite[Theorem~3.1]{ChenTrogdon2023} matched moments via perturbed measures. Closest to us, Chen \cite[Section~5.1, eqs.~(5.5)--(5.7), Theorem~5.7]{Chen2026} paired Paige's embedding with a zero-block perturbation $\Delta_0$ of $I_{k+1}\otimes A$ recovering $(T_k,\beta_k)$ and unperturbed-core starting weights (perturbed spectral measures nearby in Wasserstein-$1$ distance \cite[Remark~5.8]{Chen2026}; $Q$ follows by telescoping), and Sinha \cite[Section~7.4, Theorem~6, eq.~(111), and Corollary~5]{Sinha} adapted this to variable-block Lanczos on $k$ copies of $A$ (recovering the $k$ processed blocks by block summation, with a contractive trailing block that can alter the last off-diagonal block). In~a precursor study~\cite{Knyazev2026Plato}, the author formulated a lifted-shadow framework for simple-eigenvalue $A$, proving a universal multiplicity-one zero-leakage realization on $L^2(\Lambda,dt)$ \cite[Theorem~5.1]{Knyazev2026Plato}, an exponential Chebyshev obstruction yielding large observation-norm lower bounds under strict band isolation whenever the measured polynomial defect is sufficiently large \cite[Theorem~6.1]{Knyazev2026Plato}, and a controlled-leakage balanced finite dilation $B_{\mathrm{b}}\in\R^{N(k+2)\times N(k+2)}$ with exact compression $J_{\mathrm{b}}^T B_{\mathrm{b}} J_{\mathrm{b}}=A$, observation norm $\sqrt{2(k+1)}$, and single-Ritz-vector angle bounds \cite[Theorems~4.1 and~4.3]{Knyazev2026Plato}. The~present paper advances beyond~\cite{Knyazev2026Plato} in four substantive directions: (i)~working directly on the fixed multi-sheet core $\Acal_0=I_{\ell^2}\otimes A$ without exact compression, retaining the fixed-frame Davis minimum $\alpha_{\mathrm{opt}}=\norm{E}_2$ \cite[Proposition~3.2]{Knyazev2026Plato} (no larger than $\norm{\Delta_0}_2$ for Chen's correction) at the smaller observation norm $\kappa_{\mathrm{opt}}=\sqrt{k+1}$ (versus $\sqrt{2(k+1)}$ for the equal-weight balanced dilation of~\cite[Theorem~4.1]{Knyazev2026Plato}) and characterizing exact-$\alpha_{\mathrm{opt}}$ continuous-spectrum tail coupling; (ii)~proving model-independent Krylov singular-value and minimal-polynomial lower bounds certifying run-specific two-sided near-optimality over all admissible lifts; (iii)~lifting entire $r$-eigenvalue ghost clusters simultaneously for arbitrary multiplicities $m_i\ge 1$ to establish rank-$m_i$ collapse, bright--dark splitting, bright SVD recovery, and conditional $r$-sheet saturation, squared-norm conservation, and no-total-cancellation floors; and (iv)~extending the minimal lift, lower bounds, and balanced $q$-sheet saturation to variable-block Lanczos.

\paragraph{Main contributions and organization}
In \cref{sec:framework,sec:constructive,sec:necessary-alpha}, we formalize lifted realizations on $(\Hh_0,\Acal_0)$ (\cref{def:lifted-be,lem:core-id}) and construct a finite-rank realization for any horizon $k$ (\cref{thm:minimal-Q}) replacing Chen's $\Delta_0$ \cite[Theorem~5.7]{Chen2026} with Davis's norm-minimal symmetric completion \cite[pp.~3, 6]{Davis1984} at run-independent observation norm $\kappa_{\mathrm{opt}}=\sqrt{k+1}$, attaining the minimal perturbation norm $\alpha_{\mathrm{opt}}=\norm{E}_2\le\norm{\Delta_0}_2$ \emph{for the specified stacked frame} at rank at most $2k$ (Remark~\ref{rem:chen-davis-u}). Exploiting tail sheets $b>m$ ($m:=k+1$), \cref{cor:cont-spec} characterizes exactly when this fixed-frame minimum $\alpha_{\mathrm{opt}}$ supports coupled continuous-spectrum realizations on the same lift and observation from prescribed tail measures (full width under finite endpoint inverse moments), inducing a nonzero transformed absolutely continuous spectral density for $\phi_1$ and non-terminating continuation. To certify run-specific near-optimality relative to the unrestricted infimum $\alpha_*$ over \emph{all} admissible lifts, \cref{sec:necessary-alpha} establishes the observation-independent Krylov singular-value floor $\underline\alpha_{\mathrm{sv}}\ge\underline\alpha_{\mathrm{Ritz}}\ge 0$ (\cref{thm:necessary-alpha}), a minimal-polynomial positivity floor for $k\ge s$ (\cref{thm:minpoly-lb}), and separation from Greenbaum's tridiagonal-only cluster model (Remark~\ref{rem:greenbaum-cluster}).

In \cref{sec:ghosts,sec:block}, we develop a lifted geometric theory of ghost eigenvectors by lifting entire $r$-eigenvalue Ritz clusters simultaneously without dividing by small physical ghost norms. Model-independently (\cref{sec:ghosts-bright-dark}), exact core alignment yields rank-$m_i$ collapse (\cref{thm:rank-collapse}), bright/dark subspace splitting (\cref{thm:bright-dark}), and bright SVD extraction (\cref{cor:svd-extract} and Remark~\ref{rem:ghost-birth}). On the constructive lift (\cref{sec:ghosts-sheets}), an exact unilateral sheet-shift intertwining identity (\cref{thm:sheet-shift,cor:off-cluster}) proves conditional orthogonal $r$-sheet saturation and interference for simple eigenvalues (\cref{thm:sheet-saturation}), universal squared-norm conservation near $r$ with $\sqrt{r}$ amplification (\cref{thm:energy-conservation}), a no-total-cancellation floor (\cref{cor:no-cancel}), and uniform/zero-sum bright-dark identification (\cref{thm:bright-dark-sheets}, Remark~\ref{rem:svd-role}) whenever the localization defect $\eps_C$ and sheet-tail defect $\tau_r$ are small, plus Gram-trace excited-multiplicity separation (Remark~\ref{rem:mult-energy}). \Cref{sec:block} extends this framework to variable-block Lanczos on $m=k+1$ sheets (\cref{thm:block-lift}, preserving the final off-diagonal block untouched) and proves conditional balanced $q$-sheet saturation for arbitrary $m_i\ge 1$ when $r=qm_i$ under small localization and $q$-sheet tail defects $\eps_C,\tau_q$ (\cref{thm:block-saturation}).

Finally, \cref{sec:experiments} validates run-specific two-sided tightness (including outward ball-arithmetic certificates on the $24$-step benchmark), empirical scaling across three binary significand precisions, and single-vector and block ghost-sheet geometry; \cref{sec:conclusions} states conclusions and open problems, and Appendix~\ref{app:proofs} collects deferred proofs.

\section{Lifted backward-error framework and core identities}\label{sec:framework}
Retaining the spectral notation of \cref{sec:intro}, we write $\norm{\cdot}=\norm{\cdot}_2$ for Euclidean and spectral norms, $\norm{\cdot}_F$ for the Frobenius norm, $I_n$ (or $I$) for the identity, $\otimes$ for the Kronecker or Hilbert-space tensor product, $M(:,j)$ and $M(:,1:j)$ for column $j$ and columns $1$ through $j$, $\diag$, $\ran$, $\rank$, $\dim$, and $\tr$ for diagonal matrices, range, rank, dimension, and trace, $\col$ for vertical stacking, $\oplus$ for orthogonal block direct sum, $\triu(\cdot,1)$ for strict upper triangles, and $X\succeq 0$ for symmetric positive semi-definiteness ($X\preceq Y\iff Y-X\succeq 0$). For nonzero $x\in\R^N$ and a subspace $\Vcal\subseteq\R^N$ with orthogonal projection $\Pi_{\Vcal}$, $\sin\angle(x,\Vcal):=\norm{(I-\Pi_{\Vcal})(x/\norm{x})}$ (writing $\sin\angle(x,v):=\sin\angle(x,\mathrm{span}\{v\})$).

Fix a horizon $k\ge 1$, put $m:=k+1$, and consider a nonterminated $k$-step trajectory with unit-norm columns $Q=[q_1,\dots,q_m]\in\R^{N\times m}$ and scalars $\alpha_1,\dots,\alpha_k\in\R$, $\beta_1,\dots,\beta_k>0$ ($\beta_0:=0$; truncate if breakdown $\beta_j=0$ occurs). For each $1\le j\le k$, set $Q_j:={Q(:,1:j)}$, $T_k:=\tridiag(\beta_{i-1},\alpha_i,\beta_i)\in\R^{k\times k}$ with prefixes $T_j:={T_k(1:j,1:j)}$, $\underline{T}_j:=\col(T_j,\beta_j e_j^T)\in\R^{(j+1)\times j}$ and $\underline{I}_j:=\col(I_j,0)\in\R^{(j+1)\times j}$ ($e_j$ the $j$th coordinate vector), $Z_m:=\left[\begin{smallmatrix}T_k & \beta_k e_k\\ \beta_k e_k^T & 0\end{smallmatrix}\right]\in\R^{m\times m}$, and physical residual $F:=AQ_k-Q\Tb\in\R^{N\times k}$. Viewing $\Hh_0=\ell^2(\N)\otimes\R^N$ as square-summable sheet sequences $z=(z_1,z_2,\dots)$ ($z_b\in\R^N$), any finite $\R^{N\ell}$ embeds isometrically onto the first $\ell$ sheets, where $\Acal_0$ acts as $I_\ell\otimes A$ and $E_i^{(0)}$ as $I_\ell\otimes\Pi_i$.

\begin{definition}[Lifted self-adjoint backward-error realization]\label{def:lifted-be}
Given a nonterminated $k$-step run $(\alpha_j,\beta_j)_{j=1}^k$ and unit-norm trajectory $Q\in\R^{N\times m}$, a triple $(\Bcal,\Phi_+,D)$ on $(\Hh_0,\Acal_0)$ is a \emph{lifted self-adjoint backward-error realization of norm $\alpha\ge 0$} if $\Bcal=\Bcal^*$ is bounded on $\Hh_0$ with $\norm{\Bcal}\le 1$ (setting $\Acal:=\Acal_0+\alpha\Bcal$), $\Phi_+=[\phi_1,\dots,\phi_m]:\R^m\to\Hh_0$ is an isometry ($\Phi_+^*\Phi_+=I_m$) obeying $\Acal\Phi_k=\Phi_+\Tb$ from $\phi_1$ (so $\Phi_j:={\Phi_+(:,1:j)}$ satisfies $\Acal\Phi_j=\Phi_j T_j+\beta_j\phi_{j+1}e_j^T$ for $1\le j\le k$), and $D:\Hh_0\to\R^N$ is a bounded linear map obeying $D\Phi_+=Q$ and \emph{exact core eigenspace alignment} $DE_i^{(0)}=\Pi_i D$ for every $1\le i\le s$ simultaneously.
\end{definition}

Recovering non-orthogonal unit columns $q_j=D\phi_j$ from orthonormal $\phi_j$ forces $\norm{D}>1$: an orthogonal projection $P$ with $\norm{P\phi_j}=1$ would fix every $\phi_j$ and preserve orthogonality. The basic identities of \cref{def:lifted-be} follow (Appendix~\ref{app:proofs}).

\begin{lemma}[Core intertwining, residual identity, and spectral containment]\label{lem:core-id}
Let~$(\Bcal,\Phi_+,D)$ be a lifted self-adjoint backward-error realization of norm $\alpha\ge 0$ for $(T_k,Q)$ on $(\Hh_0,\Acal_0)$. Then exact core eigenspace alignment $DE_i^{(0)}=\Pi_i D$ ($1\le i\le s$) holds if and only if $D\Acal_0=AD$, the physical residual satisfies
\begin{equation}\label{eq:exact-res-id}
  F = AQ_k - Q\Tb = -\alpha\,D\Bcal\Phi_k,
\end{equation}
and one has $\norm{D}\ge\norm{Q}_2\ge 1$ together with $\spec(\Acal)\subseteq\Lambda_\alpha$.
\end{lemma}

\section{Constructive minimal-norm lift}\label{sec:constructive}
On $\R^{Nm}$ ($m=k+1$), set $A_0:=I_m\otimes A$ and $R:=\triu(Q^T Q,1)$, forming Paige's Gram factorization \cite[Theorem~2.1]{Paige2009}, Chen's stacked lift $U_+\in\R^{Nm\times m}$ \cite[eq.~(5.6)]{Chen2026}, and its residual $E$:
\begin{equation}\label{eq:U-E}
\begin{gathered}
  Q^T Q = I_m + R + R^T, \qquad \Gamma = (I_m+R)^{-1}, \qquad K = I_m-\Gamma = R\Gamma,\\
  U_+ = \col(Q\Gamma,\,Q\Gamma K,\,\dots,\,Q\Gamma K^{m-1}), \quad U = {U_+(:,1:k)}, \quad E = A_0 U - U_+\Tb.
\end{gathered}
\end{equation}
Define the block-sum map $D_{\mathrm{sum}}(z_1,\dots,z_m):=\sum_{b=1}^m z_b$ and diagonal isometry $J:=\col(I_N,\dots,I_N)/\sqrt{m}\in\R^{Nm\times N}$, obeying $D_{\mathrm{sum}}=\sqrt{m}\,J^T$, $\norm{D_{\mathrm{sum}}}=\sqrt{m}$, and $D_{\mathrm{sum}}(I_m\otimes\Pi_i)=\Pi_i D_{\mathrm{sum}}$. Applying Davis's norm-preserving symmetric completion \cite[pp.~3 and 6]{Davis1984} (\cref{lem:finite-known} in Appendix~\ref{app:proofs}) yields a rank-at-most-$2k$ symmetric perturbation $\Delta_{\mathrm{opt}}\in\R^{Nm\times Nm}$ with $\Delta_{\mathrm{opt}}U=-E$ and $\norm{\Delta_{\mathrm{opt}}}=\norm{E}_2$, defining $B_{\mathrm{opt}}:=A_0+\Delta_{\mathrm{opt}}$ and embedding onto sheets $1,\dots,m$ of $\Hh_0$ (Appendix~\ref{app:proofs}).

\begin{theorem}[Fixed-frame minimal-norm lifted realization]\label{thm:minimal-Q}
Given~$(U_+,E)$ in \cref{eq:U-E}, let $\Delta_{\mathrm{opt}}$ be the minimal-norm symmetric completion of \cref{lem:finite-known} ($\Delta_{\mathrm{opt}}U=-E$, $\norm{\Delta_{\mathrm{opt}}}=\norm{E}_2$, $\rank(\Delta_{\mathrm{opt}})\le 2k$), and set $\alpha_{\mathrm{opt}}:=\norm{E}_2$ and $\kappa_{\mathrm{opt}}:=\sqrt{m}=\sqrt{k+1}$. On sheets $1,\dots,m$ of $\Hh_0$ (zero beyond), define
\begin{equation}\label{eq:minimal-Q}
\begin{gathered}
  \alpha_{\mathrm{opt}}\Bcal_{\mathrm{opt}} := \Delta_{\mathrm{opt}} \oplus 0 \oplus 0 \oplus \cdots, \qquad \Acal_{\mathrm{opt}} := \Acal_0 + \alpha_{\mathrm{opt}}\Bcal_{\mathrm{opt}},\\
  \Phi_{\mathrm{opt}} := \col(U_+,0,0,\dots), \qquad J_{\mathrm{opt}} := \col(J,0,0,\dots), \qquad D_{\mathrm{opt}} := \kappa_{\mathrm{opt}} J_{\mathrm{opt}}^*.
\end{gathered}
\end{equation}
Then $(\Bcal_{\mathrm{opt}},\Phi_{\mathrm{opt}},D_{\mathrm{opt}})$ is an admissible realization of norm $\alpha_{\mathrm{opt}}$ for $(T_k,Q)$ on $(\Hh_0,\Acal_0)$ obeying $\norm{\Bcal_{\mathrm{opt}}}\le 1$, $\rank(\alpha_{\mathrm{opt}}\Bcal_{\mathrm{opt}})\le 2k$, $\spec(\Acal_{\mathrm{opt}})\subseteq\Lambda_{\alpha_{\mathrm{opt}}}$, $D_{\mathrm{opt}}\Phi_{\mathrm{opt}}=Q$, $\norm{D_{\mathrm{opt}}}=\kappa_{\mathrm{opt}}$, and $D_{\mathrm{opt}}E_i^{(0)}=\Pi_i D_{\mathrm{opt}}$ ($1\le i\le s$). Moreover, $(J_{\mathrm{opt}},D_{\mathrm{opt}})$ depend solely on $N$ and $k$, $\Phi_{\mathrm{opt}}e_1=\col(q_1,0,\dots)$ depends solely on $q_1$ (while $(\Bcal_{\mathrm{opt}},\Phi_{\mathrm{opt}})$ depend on the run), and $\alpha_{\mathrm{opt}}=\norm{E}_2$ is minimal over all self-adjoint perturbations of $\Acal_0$ generating the \emph{specified stacked frame} $\Phi_{\mathrm{opt}}$ with $(T_k,\beta_k)$.
\end{theorem}

Minimality in \cref{thm:minimal-Q} is for the fixed frame $\Phi_{\mathrm{opt}}$; varying the lifted frame (and start $\phi_1$) within \cref{def:lifted-be} can yield a strictly smaller unrestricted infimum $\alpha_*$ without a uniform approximation ratio. For instance, taking $A=\diag(-1,1)$, $k=1$, $T_1=[0]$, $\beta_1=1$, $q_1=(\sqrt{3}/2,1/2)^T$, and $q_2=Aq_1$ gives $\alpha_{\mathrm{opt}}=\norm{E}_2=1/\sqrt{2}$, whereas in symmetric/antisymmetric two-sheet coordinates (where $D_{\mathrm{opt}}(u,v)=\sqrt{2}\,u$) the orthonormal vectors $(q_1,h)/\sqrt{2}$ and $(Aq_1,Ah)/\sqrt{2}$ with $h=(1/2,\sqrt{3}/2)^T$ satisfy $\Acal_0\phi_1=\phi_2$ and $D_{\mathrm{opt}}\Phi_+=Q$, yielding $\alpha_*=0$ under the same observation map $D_{\mathrm{opt}}$.

\begin{remark}[Davis completion versus Chen's zero-block perturbation and precision scaling]\label{rem:chen-davis-u}
On the leading $m=k+1$ sheets, \cref{thm:minimal-Q} shares $A_0=I_m\otimes A$, $U_+$, and $E$ with Chen \cite[Section~5.1, eqs.~(5.5)--(5.7), and Theorem~5.7]{Chen2026} (where block-sum recovery $D_{\mathrm{sum}}U_+=Q$ follows by telescoping, though recovery is stated only for $(T_k,\beta_k)$ and the unperturbed-core spectral weights of $q_1$). Setting $G:=U^T E$ and $E_\perp:=(I-UU^T)E$, Chen's zero-block perturbation $\Delta_0:=-UGU^T-E_\perp U^T-UE_\perp^T$ obeys $\norm{E}_2\le\norm{\Delta_0}_2\le\frac{2}{\sqrt{3}}\norm{E}_2$: normalizing $\norm{E}_2=1$, for any unit core vector $x$ with $g:=|x^T Gx|$ and $e:=\norm{E_\perp x}_2$ ($g^2+e^2\le 1$) and weights $a,b\ge 0$ with $a^2+b^2=1$, the absolute Rayleigh quotient of $\Delta_0$ is at most $a^2 g+2ab e\le\sqrt{a^4+4a^2 b^2}\le 2/\sqrt{3}$ (attained at $a^2=2/3$). In \cref{sec:exp-hard}, $\norm{\Delta_0}_2$ exceeds $\alpha_{\mathrm{opt}}$ by $3\%$--$14\%$; adding Davis's orthogonal-complement corner (\cref{lem:finite-known}) attains the fixed-frame minimum $\alpha_{\mathrm{opt}}=\norm{E}_2$ at rank at most $2k$. Thus $\alpha_{\mathrm{opt}}\le\norm{\Delta_0}_2$ unconditionally; for Chen's Algorithm~1 (Paige variant~A1) with maximal horizon $k_{\max}\ge k$ and kernel accuracy parameter $\epsilon\le 1/(100k_{\max})$ \cite[Assumptions~2.1--2.3, Theorem~5.7]{Chen2026}, $\norm{\Delta_0}_2$ obeys a qualitative $k$-dependent multiple of $\epsilon\norm{A}_2$ (not an explicit universal constant). Empirically (\cref{sec:exp-hard}), $\alpha_{\mathrm{opt}}$ scales linearly with precision $u$, motivating \cref{sec:necessary-alpha}.
\end{remark}

Because $\alpha_{\mathrm{opt}}\Bcal_{\mathrm{opt}}$ vanishes on the orthogonal tail $\Hh_{\mathrm{tail}}:=\ell^2(\{m+1,\dots\})\otimes\R^N$, the unused sheets also support continuous-spectrum realizations on the exact same $(\Phi_{\mathrm{opt}},D_{\mathrm{opt}})$ (proved in Appendix~\ref{app:proofs}). Let $\Scal_{\mathrm{tail}}$ be the unilateral shift $(\Scal_{\mathrm{tail}}\xi)_b:=\xi_{b+1}$ ($b>m$) on $\ell^2(\{m+1,m+2,\dots\})$ and set $\mathcal{T}_{\mathrm{tail}}:=\tfrac{1}{2}(\Scal_{\mathrm{tail}}+\Scal_{\mathrm{tail}}^*)$ ($\norm{\mathcal{T}_{\mathrm{tail}}}=1$, purely absolutely continuous spectrum $[-1,1]$).

\begin{corollary}[Exact-$\alpha_{\mathrm{opt}}$ continuous-spectrum realizations from prescribed tail densities]\label{cor:cont-spec}
Retain $(U_+,U,E,G,E_\perp,N_0,\Delta_{\mathrm{opt}},B_{\mathrm{opt}})$ and $(\Phi_{\mathrm{opt}},D_{\mathrm{opt}},\alpha_{\mathrm{opt}},\kappa_{\mathrm{opt}})$ from \cref{thm:minimal-Q} and \cref{lem:finite-known}, assume $\alpha_{\mathrm{opt}}>0$, and put $\Hh_{\mathrm{fin}}:=\R^{Nm}$, $\phi_m:={\Phi_{\mathrm{opt}}(:,m)}$, $\Hh_k:=\ran\Phi_k$, $\Hh_{\mathrm{rem}}:=\Hh_{\mathrm{fin}}\ominus\Hh_k$, $\Omega_0:=I_{\Hh_{\mathrm{rem}}}-N_0 N_0^*\succeq 0$, $S_{\mathrm{sat}}:=\Hh_k\oplus\ker(\Omega_0)$, $\Kcal_0:=\Kcal(B_{\mathrm{opt}},\phi_1):=\mathrm{span}\{B_{\mathrm{opt}}^\ell\phi_1:\ell\ge 0\}$, and pure-point subspace $\Hh_{\mathrm{pp}}(\Acal)$.
(i)~Putting $\alpha_{\mathrm{opt}}\Bcal_{\mathrm{cont}}:=\Delta_{\mathrm{opt}}\oplus(\alpha_{\mathrm{opt}}\mathcal{T}_{\mathrm{tail}}\otimes I_N)$ and $\Acal_{\mathrm{cont}}:=\Acal_0+\alpha_{\mathrm{opt}}\Bcal_{\mathrm{cont}}$ yields an admissible realization $(\Bcal_{\mathrm{cont}},\Phi_{\mathrm{opt}},D_{\mathrm{opt}})$ with $\norm{\Bcal_{\mathrm{cont}}}=1$ and $\spec(\Acal_{\mathrm{cont}})=\spec_{\mathrm{ess}}(\Acal_{\mathrm{cont}})=\Lambda_{\alpha_{\mathrm{opt}}}$ on unused reducing tail sheets (leaving $\phi_1\in\Hh_{\mathrm{pp}}(\Acal_{\mathrm{cont}})$).
(ii)~On fixed $(\Phi_{\mathrm{opt}},D_{\mathrm{opt}})$, an admissible realization of \emph{exact fixed-frame minimal norm $\alpha=\alpha_{\mathrm{opt}}$} with $\phi_1\notin\Hh_{\mathrm{pp}}(\Acal)$ exists iff $\Kcal_0\not\subseteq S_{\mathrm{sat}}$ (holding whenever $\norm{N_0^*\phi_m}_2<1$, failing e.g.\ for $A=\diag(0,1)$, $Q=I_2$, $T_1=[0]$, $\beta_1=1$). When $\Kcal_0\not\subseteq S_{\mathrm{sat}}$, let $d\ge k$ be minimal with $v_d:=B_{\mathrm{opt}}^d\phi_1\notin S_{\mathrm{sat}}$ ($d=k$ if $\norm{N_0^*\phi_m}_2<1$), $\chi:=\Omega_0 P_{\Hh_{\mathrm{rem}}}v_d\ne 0$, and $\nu_d:=\ip{v_d}{\chi}>0$. For~any prescribed atom-free tail probability measures $\{\mu_i\}_{i=1}^s$ on $[-1,1]$ with nonzero AC densities $w_i$ (zero off $[-1,1]$) and Jacobi operators $\mathcal{J}_i$ on $\ell^2(\{m+1,\dots\})$ ($\norm{\mathcal{J}_i}\le 1$, cyclic vector $e_{m+1}$), unit $v_i\in\Vcal_i$, weights $\xi_i>0$ ($\sum_{i=1}^s\xi_i^2=1$), $h_{\mathrm{coup}}:=\sum_{i=1}^s\xi_i(e_{m+1}\otimes v_i)$, any $\alpha_{\mathrm{tail}}\in(0,\alpha_{\mathrm{opt}})$ and $0<\omega\le\sqrt{\alpha_{\mathrm{opt}}(\alpha_{\mathrm{opt}}-\alpha_{\mathrm{tail}})/\nu_d}$ (or full width $\alpha_{\mathrm{tail}}=\alpha_{\mathrm{opt}}$ with $0<\omega\le\alpha_{\mathrm{opt}}/\sqrt{\nu_d\sum_i\xi_i^2 C_{\mu_i}}$ provided the endpoint inverse moments $C_{\mu_i}:=\max_{\sigma=\pm 1}\int_{-1}^1(1-\sigma t)^{-1}\,d\mu_i(t)$ are finite, e.g.\ $\mathcal{T}_{\mathrm{tail}}$ with $C_{\mu_i}=2$, whereas uniform Legendre $\mu_i$ requires $\alpha_{\mathrm{tail}}<\alpha_{\mathrm{opt}}$),
\begin{equation}\label{eq:cont-coup}
\begin{gathered}
  \alpha_{\mathrm{opt}}\Bcal_{\mathrm{coup}} := \Bigl(\Delta_{\mathrm{opt}}\oplus\sum_{i=1}^s\bigl(\alpha_{\mathrm{tail}}\mathcal{J}_i\otimes\Pi_i\bigr)\Bigr) + \omega\bigl(h_{\mathrm{coup}}\chi^* + \chi h_{\mathrm{coup}}^*\bigr),\\
  \Acal_{\mathrm{coup}} := \Acal_0 + \alpha_{\mathrm{opt}}\Bcal_{\mathrm{coup}}
\end{gathered}
\end{equation}
gives an admissible realization of exact norm $\alpha_{\mathrm{opt}}$ ($\norm{\Bcal_{\mathrm{coup}}}=1$) with $\spec_{\mathrm{ess}}(\Acal_{\mathrm{coup}})$ equal to $\bigcup_{i=1}^s(\lambda_i+\alpha_{\mathrm{tail}}\mathrm{supp}(\mu_i))$ ($\spec=\spec_{\mathrm{ess}}=\Lambda_{\alpha_{\mathrm{opt}}}$ if $\mathrm{supp}(\mu_i)=[-1,1]$ at full width) such that the spectral measure of $\phi_1$ has a strictly positive transformed AC density (explicitly given by the resolvent formula in Appendix~\ref{app:proofs}) a.e.\ where the tail input density $\tilde w(\lambda):=\sum_{i=1}^s\xi_i^2\alpha_{\mathrm{tail}}^{-1}w_i((\lambda-\lambda_i)/\alpha_{\mathrm{tail}})$ is strictly positive, so exact Lanczos never terminates. When~$\Kcal_0\subseteq S_{\mathrm{sat}}$, any $\alpha>\alpha_{\mathrm{opt}}$ restores coupling via $M_\alpha:=(\alpha^2 I_k-G^2)^{1/2}$, $N_\alpha:=E_\perp M_\alpha^{-1}$, $\Delta_\alpha:=-UGU^T-E_\perp U^T-UE_\perp^T+N_\alpha G N_\alpha^T$, and $\chi=\phi_m$ (with $c_\alpha:=1-\alpha_{\mathrm{opt}}^2/\alpha^2>0$), taking $0<\omega\le\sqrt{\alpha(\alpha-\alpha_{\mathrm{tail}})c_\alpha}$ ($\alpha_{\mathrm{tail}}<\alpha$) or $\omega\le\alpha\sqrt{c_\alpha/\sum_i\xi_i^2 C_{\mu_i}}$ ($\alpha_{\mathrm{tail}}=\alpha$, $C_{\mu_i}<\infty$).
\end{corollary}

\Cref{cor:cont-spec} shows finite-horizon spectral-type non-uniqueness in $(\Hh_0,\Acal_0)$: $(T_k,Q)$ cannot distinguish discrete clusters (\cref{thm:minimal-Q}, cf.\ \cite[Theorem~5.7, Remark~5.8]{Chen2026}, \cite[Theorem~1$'$]{Greenbaum1989}) from continuous bands around $\spec(A)$ (compare regular-spectrum moment matching in \cite[Theorem~3.1]{ChenTrogdon2023}), even at fixed-frame minimal norm $\alpha_{\mathrm{opt}}$ when $\Kcal_0\not\subseteq S_{\mathrm{sat}}$, and \cref{sec:ghosts} holds identically for both.

\section{Model-independent lower bounds on \texorpdfstring{$\alpha$}{alpha}}\label{sec:necessary-alpha}
To assess how closely $\alpha_{\mathrm{opt}}=\norm{E}_2$ approaches the unrestricted infimum $\alpha_*$ over \emph{all} admissible realizations on $(\Hh_0,\Acal_0)$ for a given run, we establish universal lower bounds whose spectral and polynomial floors are independent of $\Phi_+$ and $D$ (while the residual floor depends only on $\norm{D}$). Put~$\mu_{\mathrm{out}}:=\tfrac{1}{2}(\lambda_1+\lambda_s)$, $R_{\mathrm{out}}:=\tfrac{1}{2}(\lambda_s-\lambda_1)$, and for $s\ge 2$ the gap midpoints $\mu_i:=\tfrac{1}{2}(\lambda_i+\lambda_{i+1})$ and half-widths $R_i:=\tfrac{1}{2}(\lambda_{i+1}-\lambda_i)$ ($1\le i\le s-1$).

\begin{theorem}[Residual, Ritz-distance, and Krylov singular-value lower bounds on $\alpha$]\label{thm:necessary-alpha}
Let $(\Bcal,\Phi_+,D)$ be any lifted self-adjoint backward-error realization of norm $\alpha\ge 0$ for $(T_k,Q)$ on $(\Hh_0,\Acal_0)$, and set $\kappa:=\norm{D}\ge 1$. Then $\alpha\ge\max\{\norm{F}_2/\kappa,\,\underline\alpha_{\mathrm{sv}}\}$, with nonnegative observation-independent floor $\underline\alpha_{\mathrm{sv}}\ge\underline\alpha_{\mathrm{Ritz}}\ge 0$:
\begin{equation}\label{eq:alpha-sv-lb}
\begin{aligned}
  \underline\alpha_{\mathrm{sv}} &:= \max\!\Bigl\{0,\;\lambda_{\max}(T_k)-\lambda_s,\;\lambda_1-\lambda_{\min}(T_k),\;\sigma_{\max}(\Tb-\mu_{\mathrm{out}}\underline{I}_k)-R_{\mathrm{out}},\\
  &\qquad\qquad \max_{1\le i\le s-1}\bigl(R_i-\sigma_{\min}(\Tb-\mu_i\underline{I}_k)\bigr)\Bigr\}\\
  &\ge \underline\alpha_{\mathrm{Ritz}} := \max\!\Bigl\{0,\;\max_{1\le j\le k}\,\max_{\substack{T_j y=\theta y\\ \norm{y}=1}}\bigl(\dist(\theta,\spec A) - \beta_j|e_j^T y|\bigr)\Bigr\}
\end{aligned}
\end{equation}
(omitting the gap maximum when $s=1$).
\end{theorem}
\begin{proof}
From \cref{eq:exact-res-id}, $\norm{F}_2=\alpha\norm{D\Bcal\Phi_k}_2\le\alpha\kappa$, and $\alpha\ge 0$. Since $\spec(\Acal)\subseteq\Lambda_\alpha$, which lies in $[\lambda_1-\alpha,\lambda_s+\alpha]$ (\cref{lem:core-id}), and $\Phi_+$ is an isometry obeying $\Acal\Phi_k=\Phi_+\Tb$, Rayleigh bounds give $\lambda_{\max}(T_k)\le\lambda_s+\alpha$ and $\lambda_{\min}(T_k)\ge\lambda_1-\alpha$, while $\sigma_{\max}(\Tb-\mu_{\mathrm{out}}\underline{I}_k)$ equals $\norm{(\Acal-\mu_{\mathrm{out}}I)\Phi_k}_2$, which is at most $\norm{\Acal-\mu_{\mathrm{out}}I}_2\le R_{\mathrm{out}}+\alpha$. On each gap $(\lambda_i,\lambda_{i+1})$, every unit $w\in\R^k$ yields $\psi:=\Phi_k w$ with $R_i-\alpha\le\dist(\mu_i,\spec\Acal)$ bounded above by $\norm{(\Acal-\mu_i I)\psi}_2=\norm{(\Tb-\mu_i\underline{I}_k)w}_2$ \cite[Theorem~3.1, eqs.~(3.18)--(3.19)]{Teschl2009}; minimizing over $\norm{w}=1$ gives $R_i-\sigma_{\min}(\Tb-\mu_i\underline{I}_k)\le\alpha$, proving $\alpha\ge\underline\alpha_{\mathrm{sv}}$. For any $1\le j\le k$ and unit Ritz pair $T_j y=\theta y$ ($\zeta:=\beta_j|e_j^T y|$), padding $w:=\col(y,0)\in\R^k$ gives $\theta-\lambda_s-\zeta\le\lambda_{\max}(T_k)-\lambda_s$ if $\theta>\lambda_s$ (and symmetrically if $\theta<\lambda_1$), while for $\theta\in[\lambda_i,\lambda_{i+1}]$ with $\delta:=\dist(\theta,\spec A)\le R_i$, column nesting yields $\sigma_{\min}(\Tb-\mu_i\underline{I}_k)\le\norm{(\underline{T}_j-\mu_i\underline{I}_j)y}_2$, which equals $\sqrt{(R_i-\delta)^2+\zeta^2}\le(R_i-\delta)+\zeta$, proving $\underline\alpha_{\mathrm{sv}}\ge\underline\alpha_{\mathrm{Ritz}}\ge 0$.
\end{proof}

By Weyl's inequality, $\mu\mapsto\sigma_{\min}(\Tb-\mu\underline{I}_k)$ is $1$-Lipschitz, so the positive part of $\sup_{\mu\in\R}(\dist(\mu,\spec A)-\sigma_{\min}(\Tb-\mu\underline{I}_k))$ is attained at the $s-1$ midpoints $\mu_i$ and $\mu\to\pm\infty$; with the separate outer $\sigma_{\max}$ bound, $\underline\alpha_{\mathrm{sv}}$ needs only $s+1$ evaluations at step $k$ and sharpens each gap Ritz bound $\delta-\zeta$ to $R_i-\sqrt{(R_i-\delta)^2+\zeta^2}$ (at least $\delta-\zeta^2/(2(R_i-\delta))$ for $\delta<R_i$, reducing to $R_i-\zeta$ at $\delta=R_i$, with zero residual loss outside $[\lambda_1,\lambda_s]$). Whenever $\underline\alpha_{\mathrm{sv}}>0$, the run-specific ratio $\alpha_{\mathrm{opt}}/\underline\alpha_{\mathrm{sv}}$ bounds $\alpha_{\mathrm{opt}}/\alpha_*$ from above; in \cref{sec:exp-hard}, $\alpha_{\mathrm{opt}}/\underline\alpha_{\mathrm{sv}}\in[1.12,4.31]$ across the four \cref{fig:hard}(a) horizons (under $2\times$ on all four challenging \cref{fig:hard}(b) spectra). Next, \cref{thm:minpoly-lb} (Appendix~\ref{app:proofs}) ensures $\alpha>0$ for $k\ge s$.

\begin{theorem}[Minimal-polynomial strict-positivity floor for $k\ge s$]\label{thm:minpoly-lb}
Let~any lifted self-adjoint backward-error realization $(\Bcal,\Phi_+,D)$ of norm $\alpha\ge 0$ for $(T_k,Q)$ on $(\Hh_0,\Acal_0)$ be given, and put $P_{\min}(t):=\prod_{i=1}^s(t-\lambda_i)$. Whenever $k\ge s$, independently of $D$ and $Q$, it satisfies
\begin{equation}\label{eq:alpha-pa-lb}
  \alpha\max_{1\le i\le s}\prod_{\ell\ne i}\bigl(|\lambda_\ell-\lambda_i|+\alpha\bigr) \ge \max_{t\in\Lambda_\alpha}|P_{\min}(t)| \ge \norm{P_{\min}(Z_m)e_1}_2 \ge \beta_1\beta_2\cdots\beta_s > 0,
\end{equation}
taking the empty product to be $1$ if $s=1$. Consequently, no nonterminated run of length $k\ge s$ admits $\alpha=0$, even when $s\le k<N$ for a matrix with repeated eigenvalues.
\end{theorem}

\begin{remark}[Separation from Greenbaum's tridiagonal-only cluster model]\label{rem:greenbaum-cluster}
\mbox{Reproducing}~$T_k$ alone \cite[Theorem~1$'$, eq.~(7.31)]{Greenbaum1989} allows block-diagonal $\alpha\Bcal$ commuting with every $E_i^{(0)}$. Simultaneous $(T_k,Q)$ recovery under $DE_i^{(0)}=\Pi_i D$ separates the two regimes: without cross-eigenspace coupling, \emph{cluster alignment} $DE_i(\Acal)=\Pi_i D$ for the spectral projection $E_i(\Acal)$ of $\Acal$ onto $[\lambda_i-\alpha,\lambda_i+\alpha]$ ($\alpha<g/2$) yields, by our alignment and spectral-gap argument for any unit Ritz state $\psi$ ($x:=D\psi$, $\zeta:=\norm{(\Acal-\theta I)\psi}_2$) with $\gamma_i(\theta):=\min_{p\ne i}|\lambda_p-\theta|>\alpha$, $\norm{(I-\Pi_i)x}_2\le\norm{D}\zeta/(\gamma_i(\theta)-\alpha)$. Whenever~$\norm{(I-\Pi_i)x}_2>0$ and $\zeta>0$, this conditional bound forces $\norm{D}\ge(\gamma_i(\theta)-\alpha)\norm{(I-\Pi_i)x}_2/\zeta$ (likewise on band-diagonal $L^2(\Lambda_\alpha,d\mu)$), whereas \cref{cor:cont-spec} attains $\norm{D_{\mathrm{opt}}}=\sqrt{k+1}$ via cross-eigenspace coupling (compare the narrower squared-component comparison in \cite[eq.~(8.21)]{Greenbaum1989}).
\end{remark}

\section{Lifted geometry of ghost eigenvectors: bright/dark states, sheet quantization, and energy conservation}\label{sec:ghosts}
We now apply $(\Hh_0,\Acal_0,\Acal=\Acal_0+\alpha\Bcal,D)$ to explain ghost eigenvectors beyond single-vector residual bounds: model-independent rank-$m_i$ collapse, bright/dark splitting, and bright SVD extraction (\cref{sec:ghosts-bright-dark}), followed by unilateral sheet-shift saturation, interference, and universal squared-norm conservation on the constructive lift (\cref{sec:ghosts-sheets}).

\subsection{Model-independent cluster rank collapse, bright/dark states, and SVD extraction}\label{sec:ghosts-bright-dark}
Classical single-vector residual bounds \cite[Section~2, $\sin\Theta$ theorem, pp.~10--11; Theorem~6.1, pp.~26--27]{DavisKahan1970} divide by the individual physical Ritz-vector norm $\nu_\ell:=\norm{x_\ell}_2$ (with $x_\ell:=Q_j y_\ell$), degrading whenever a ghost exhibits severe norm cancellation ($\nu_\ell\ll 1$, as occurs down to $\nu_\ell\approx 5.0\times 10^{-3}$ in \cref{sec:exp-ghost-sheets}) without commensurate residual cancellation. Lifting an \emph{entire $r$-eigenvalue cluster simultaneously} into $\Hh_0$ eliminates division by $\nu_\ell$ and reveals the bright/dark state structure of ghost clusters.

Throughout \cref{sec:ghosts-bright-dark}, let $(\Bcal,\Phi_+,D)$ be any lifted self-adjoint backward-error realization of norm $\alpha\ge 0$ for $(T_k,Q)$ on $(\Hh_0,\Acal_0)$ (\cref{def:lifted-be}). Fix step $1\le j\le k$ and a Ritz cluster $C\subseteq\{1,\dots,j\}$ of size $r\ge 1$, ordering its $r$ Ritz pairs of $T_j$ as $(\theta_\ell,y_\ell)$ ($\ell=1,\dots,r$) with orthonormal eigenvectors $Y_C=[y_1,\dots,y_r]\in\R^{j\times r}$ ($T_j Y_C=Y_C\Theta_C$, $\Theta_C=\diag(\theta_1,\dots,\theta_r)$, $Y_C^T Y_C=I_r$), and set $\Psi_C=[\psi_1,\dots,\psi_r]:=\Phi_j Y_C$, $\zeta_C:=\beta_j Y_C^T e_j\in\R^r$, and $X_C=[x_1,\dots,x_r]:=Q_j Y_C=D\Psi_C\in\R^{N\times r}$. When~$s\ge 2$, fix an eigenvalue $\lambda_i$ of $A$ with multiplicity $m_i=\rank\Pi_i$ and gap $g_i>0$, and set $\delta_C:=\max_{1\le\ell\le r}|\theta_\ell-\lambda_i|$ and $\gamma_i(C):=\min_{1\le\ell\le r,\,p\ne i}|\lambda_p-\theta_\ell|$ (Appendix~\ref{app:proofs}).

\begin{lemma}[Ritz localization and norm-independent lifted core trapping]\label{lem:lifted-trapping}
\mbox{Every}~Ritz pair $(\theta_\ell,y_\ell)$ ($1\le\ell\le r$, $\zeta_\ell:=|(\zeta_C)_\ell|$) obeys
\begin{equation}\label{eq:scalarcert}
  \dist(\theta_\ell,\spec A) \le \alpha + \zeta_\ell, \qquad \lambda_1 - \alpha \le \theta_\ell \le \lambda_s + \alpha.
\end{equation}
Moreover, when $s\ge 2$, the orthonormal lifted cluster $\Psi_C$ ($\Psi_C^*\Psi_C=I_r$) satisfies
\begin{equation}\label{eq:lifted-trapping}
  \norm{(I-E_i^{(0)})\Psi_C}_2 \le \eta_C := \frac{\sqrt{\delta_C^2 + \|\zeta_C\|_2^2} + \alpha}{g_i},
\end{equation}
and whenever $\gamma_i(C)>0$,
\begin{equation}\label{eq:lifted-trapping-F}
  \eps_C := \norm{(I-E_i^{(0)})\Psi_C}_F \le \eta_{C,F} := \frac{\norm{\zeta_C}_2 + \sqrt{r}\,\alpha}{\gamma_i(C)}.
\end{equation}
\end{lemma}

Applying $DE_i^{(0)}=\Pi_i D$ to \cref{lem:lifted-trapping} yields norm-independent rank-$m_i$ collapse (cf.\ \cite[Corollary~7, sec.~7.7]{Sinha}; proved in Appendix~\ref{app:proofs}).

\begin{theorem}[Simultaneous cluster rank-$m_i$ collapse]\label{thm:rank-collapse}
When $s\ge 2$, exact core alignment splits $X_C=D\Psi_C$ orthogonally as
\begin{equation}\label{eq:Xc-split}
  X_C = X_C^{\mathrm{core}} + \Delta X_C, \qquad X_C^{\mathrm{core}} := \Pi_i D\Psi_C, \qquad \Delta X_C := (I-\Pi_i)X_C,
\end{equation}
with $\Delta X_C=[\Delta x_1,\dots,\Delta x_r]=D(I-E_i^{(0)})\Psi_C$, $\rank(X_C^{\mathrm{core}})\le m_i$, $\norm{\Delta X_C}_2\le\norm{D}\eta_C$, and, whenever $\gamma_i(C)>0$, the Frobenius bound
\begin{equation}\label{eq:DeltaXc-F}
  \norm{\Delta X_C}_F \le \min\!\left\{\norm{D}\eta_{C,F},\; \frac{\norm{F(:,1:j)Y_C}_F + \norm{\zeta_C}_2}{\gamma_i(C)}\right\}.
\end{equation}
Consequently, whenever $r>m_i$, $\sigma_{m_i+1}(X_C)\le\norm{\Delta X_C}_2\le\norm{D}\eta_C$.
\end{theorem}

\begin{theorem}[Bright/dark lifted subspace decomposition]\label{thm:bright-dark}
When $s\ge 2$, setting $\Lcal_C:=\ran\Psi_C\subset\Hh_0$, $\Lcal_{\mathrm{dark}}:=\ker(\Pi_i D|_{\Lcal_C})$, and $\Lcal_{\mathrm{bright}}:=\Lcal_C\ominus\Lcal_{\mathrm{dark}}$ yields $\dim\Lcal_{\mathrm{bright}}\le m_i$ and $\dim\Lcal_{\mathrm{dark}}\ge\max(0,r-m_i)$. Every unit dark state $\psi\in\Lcal_{\mathrm{dark}}$ obeys $\norm{(\Acal-\lambda_i I)\psi}_2\le\sqrt{\delta_C^2+\|\zeta_C\|_2^2}$ and $\norm{(I-E_i^{(0)})\psi}_2\le\eta_C$, yet is annihilated by $D$ down to $\norm{D\psi}_2\le\norm{D}\eta_C$.
\end{theorem}
\begin{proof}
Rank--nullity for $\Pi_i D|_{\Lcal_C}:\Lcal_C\to\Vcal_i$ gives the dimension bounds. Any unit $\psi=\Psi_C w\in\Lcal_{\mathrm{dark}}$ ($\norm{w}_2=1$) satisfies $(\Acal-\lambda_i I)\psi=\Psi_C(\Theta_C-\lambda_i I_r)w+(\zeta_C^T w)\phi_{j+1}$ (norm at most $\sqrt{\delta_C^2+\|\zeta_C\|_2^2}$ since $\Psi_C^*\phi_{j+1}=0$), $\norm{(I-E_i^{(0)})\psi}_2\le\eta_C$ by \cref{eq:lifted-trapping}, and $D\psi=D(I-E_i^{(0)})\psi$, giving $\norm{D\psi}_2\le\norm{D}\eta_C$.
\end{proof}

\begin{corollary}[Computable bright SVD eigenspace extraction]\label{cor:svd-extract}
Under \cref{thm:rank-collapse}, whenever $r\ge m_i$ and $\sigma_{m_i}(X_C)>0$, the leading $m_i$ left singular vectors $U_{m_i}\in\R^{N\times m_i}$ of $X_C$ satisfy
\begin{equation}\label{eq:svd-extract}
  \norm{(I-\Pi_i)U_{m_i}}_2 \le \frac{\norm{\Delta X_C}_2}{\sigma_{m_i}(X_C)}.
\end{equation}
For a simple eigenvalue ($m_i=1$, $\Pi_i=v_i v_i^T$), writing $c_C:=X_C^T v_i\in\R^r$ yields $X_C=v_i c_C^T+\Delta X_C$, $\norm{c_C}_2^2\le\sigma_1(X_C)^2\le\norm{c_C}_2^2+\norm{\Delta X_C}_2^2$, and (for $c_C\ne 0$) a unique (up to sign) unit bright state $\psi_{\mathrm{bright}}:=\Psi_C(c_C/\norm{c_C}_2)$ spanning $\Lcal_{\mathrm{bright}}$ with $x_\ell=\norm{c_C}_2\ip{\psi_\ell}{\psi_{\mathrm{bright}}}v_i+\Delta x_\ell$ ($1\le\ell\le r$), while the leading left singular vector $u_1$ satisfies $\sin\angle(u_1,v_i)\le\norm{\Delta X_C}_2/\sigma_1(X_C)$, hence at most $\norm{\Delta X_C}_2/\norm{c_C}_2$.
\end{corollary}
\begin{proof}
From the thin SVD $X_C=U_X\Sigma_X W_X^T$, $U_{m_i}=X_C W_{m_i}\Sigma_{m_i}^{-1}$ gives $(I-\Pi_i)U_{m_i}=\Delta X_C W_{m_i}\Sigma_{m_i}^{-1}$, proving \cref{eq:svd-extract}. For $m_i=1$, $v_i^T\Delta X_C=0$ gives $X_C^T X_C=c_C c_C^T+\Delta X_C^T\Delta X_C$, yielding the bounds on $\sigma_1(X_C)$. Since $\Psi_C w\in\Lcal_{\mathrm{dark}}$ holds if and only if $c_C^T w=0$, $\psi_{\mathrm{bright}}$ spans $\Lcal_{\mathrm{bright}}$ and $(c_C)_\ell=\ip{D\psi_\ell}{v_i}=\ip{\psi_\ell}{\Psi_C c_C}$, which equals $\norm{c_C}_2\ip{\psi_\ell}{\psi_{\mathrm{bright}}}$.
\end{proof}

For a single nonzero Ritz vector $x$ with $\gamma_i(\theta)>0$ and arbitrary multiplicity $m_i\ge 1$, direct spectral decomposition gives $\norm{(A-\theta I)x}_2\ge\gamma_i(\theta)\norm{(I-\Pi_i)x}_2$, hence $\sin\angle(x,\Vcal_i)\le\norm{(A-\theta I)x}_2/(\norm{x}_2\gamma_i(\theta))$ \cite[Section~2, pp.~10--11; Theorem~6.1, pp.~26--27]{DavisKahan1970}, which degrades for $\norm{x}_2\ll 1$ without proportional residual decay, whereas \cref{eq:svd-extract} approximates $\Vcal_i$ via $U_{m_i}$ directly with denominator $\sigma_{m_i}(X_C)$.

\begin{remark}[Degenerate perturbation and sequential ghost arrival]\label{rem:ghost-birth}
At $\alpha=0$, $E_i^{(0)}p(\Acal_0)\phi_1=p(\lambda_i)E_i^{(0)}\phi_1$ produces no ghosts. Once $0<\alpha<g_i/2$, the spectral projection $E_i(\Acal)$ onto $[\lambda_i-\alpha,\lambda_i+\alpha]$ obeys $\norm{(\Acal_0-\lambda_i I)\psi}\le 2\alpha\norm{\psi}$ on $\Ecal_i:=\ran E_i(\Acal)$, giving $\norm{(I-E_i^{(0)})E_i(\Acal)}_2\le 2\alpha/g_i$ and $\norm{(I-\Pi_i)DE_i(\Acal)}_2\le 2\alpha\norm{D}/g_i$. For~$H_i$ defined by $\alpha^{-1}(\Acal-\lambda_i I)|_{\Ecal_i}$ ($\norm{H_i}\le 1$) and $\phi_{1,i}:=E_i(\Acal)\phi_1$, Taylor expansion expresses $E_i(\Acal)p(\Acal)\phi_1$ as $\sum_{d=0}^{\deg p}\frac{\alpha^d}{d!}p^{(d)}(\lambda_i)H_i^d\phi_{1,i}$: heuristically, as successive Ritz values suppress lower derivatives $p^{(d)}(\lambda_i)$, unit orthogonalized Krylov combinations of $H_i^d\phi_{1,i}\in\Ecal_i$ emerge and collapse under $D$ onto $\Vcal_i$ to within $2\alpha\norm{D}/g_i$ in norm. For a complementary overlap-driven lower bound certifying how accumulated basis overlap produces additional nearby Ritz values, see~\cite[Section~7.7, Theorem~8]{Sinha}; \cref{sec:ghosts-bright-dark,sec:ghosts-sheets} characterize the lifted bright--dark and sheet-saturation geometry of such clusters without normalizing small-norm ghosts.
\end{remark}

\subsection{Sheet-shift intertwining, \texorpdfstring{$r$}{r}-sheet saturation, and universal energy conservation}\label{sec:ghosts-sheets}
On $(\Phi_{\mathrm{opt}},D_{\mathrm{opt}})$ from \cref{thm:minimal-Q} and \cref{cor:cont-spec} ($m=k+1$), define the \emph{unilateral sheet-shift operator} $\Scal:\Hh_0\to\Hh_0$,
\begin{equation}\label{eq:sheet-shift-def}
  \Scal(z_1,z_2,z_3,\dots) := (z_2,z_3,z_4,\dots) \qquad (\norm{\Scal}=1).
\end{equation}
Because every sheet of $\Acal_0=I_{\ell^2}\otimes A$ is identical, $\Scal$ commutes with $\Acal_0$ while acting on $\Phi_{\mathrm{opt}}$ as right multiplication by Paige's strictly upper-triangular shift $K=R(I_m+R)^{-1}$ from \cref{eq:U-E}. Throughout \cref{sec:ghosts-sheets}, for $1\le j\le k$, put $\Phi_j:={\Phi_{\mathrm{opt}}(:,1:j)}$, $\phi_{j+1}:={\Phi_{\mathrm{opt}}(:,j+1)}$, $K_j:={K(1:j,1:j)}$, $k_{j+1}:={K(1:j,j+1)}\in\R^j$, and $E_j^{\mathrm{pad}}:=\col({E(:,1:j)},0,\dots)$ (Appendix~\ref{app:proofs}).

\begin{theorem}[Exact sheet-shift intertwining and commutator identity]\label{thm:sheet-shift}
On~$\Phi_{\mathrm{opt}}$ of \cref{thm:minimal-Q} and \cref{cor:cont-spec} ($\alpha_{\mathrm{opt}}=\norm{E}_2$), $\Scal$ in \cref{eq:sheet-shift-def} obeys $\Scal\Acal_0=\Acal_0\Scal$, $\Scal E_i^{(0)}=E_i^{(0)}\Scal$ ($1\le i\le s$),
\begin{equation}\label{eq:shift-exact}
  \Scal\Phi_{\mathrm{opt}} = \Phi_{\mathrm{opt}}K, \qquad \Scal\Phi_j = \Phi_j K_j, \qquad \Scal\phi_{j+1} = \Phi_j k_{j+1},
\end{equation}
and the backward-error commutator identity
\begin{equation}\label{eq:K-comm}
  K_j T_j - T_j K_j + \beta_j k_{j+1}e_j^T = \Phi_j^*\bigl(E_j^{\mathrm{pad}}K_j - \Scal E_j^{\mathrm{pad}}\bigr),
\end{equation}
whose spectral norm is at most $2\norm{E(:,1:j)}_2\le 2\alpha_{\mathrm{opt}}$.
\end{theorem}
Conversely, \cref{eq:shift-exact} is rigid under $D_{\mathrm{opt}}$: any $\Phi_+:\R^m\to\Hh_0$ obeying $\Scal\Phi_+=\Phi_+ K$ and $D_{\mathrm{opt}}\Phi_+=Q$ has blocks $\Phi_+^{(b)}=\Phi_+^{(1)}K^{b-1}$ ($1\le b\le m$, zero for $b>m$ as $K^m=0$) summing to $Q=\Phi_+^{(1)}\Gamma^{-1}$, forcing $\Phi_+=\Phi_{\mathrm{opt}}$.

\begin{corollary}[Off-cluster invariance and exact sheet-tail norm]\label{cor:off-cluster}
For any $r$-eigenvalue Ritz cluster $C\subseteq\{1,\dots,j\}$ of $T_j$ ($T_j Y_C=Y_C\Theta_C$, $Y_C^T Y_C=I_r$, $\Psi_C=\Phi_j Y_C$), $\norm{\Scal^b\Psi_C}_F=\norm{K_j^b Y_C}_F$ for every $b\ge 1$. Whenever $1\le r<j$ and $C$ is separated from $\Theta_\perp=\diag(\theta'_1,\dots,\theta'_{j-r})$ by $\gamma_C:=\min_{\ell,\ell'}|\theta'_{\ell'}-\theta_\ell|>0$ (with $Y=[Y_C,\;Y_\perp]$, $T_j Y_\perp=Y_\perp\Theta_\perp$), setting $K_C:=Y_C^T K_j Y_C$ and $K_{21}:=Y_\perp^T K_j Y_C$ gives $\Scal\Psi_C=\Psi_C K_C+\Phi_j Y_\perp K_{21}$ obeying the off-cluster bound
\begin{equation}\label{eq:K21-bound}
  \norm{K_{21}}_F \le \frac{2\sqrt{r}\,\norm{E(:,1:j)}_2 + \norm{\zeta_C}_2}{\gamma_C} \le \frac{2\sqrt{r}\,\alpha_{\mathrm{opt}} + \norm{\zeta_C}_2}{\gamma_C},
\end{equation}
independently of whether complementary Ritz values have converged.
\end{corollary}

Thus a converged cluster $\Psi_C$ stays nearly $\Scal$-invariant whenever $\norm{K_{21}}_F$ is small (as in the $j=16$ emergence example of \cref{sec:exp-ghost-sheets}, where $\norm{Y_C^T K_{16} Y_\perp}_2\approx 0.967$ while $\norm{K_{21}}_F\approx 5.2\times 10^{-8}$). Next, fix a simple eigenvalue $\lambda_i$ ($m_i=1$, unit eigenvector $v_i$; $\eps_C=0$ and $\Delta X_C=0$ if $s=1$) and an $r$-eigenvalue cluster $C\subseteq\{1,\dots,j\}$ ($1\le r\le j\le k$) with $\Psi_C=\col(\Psi_C^{(1)},\dots,\Psi_C^{(m)},0,\dots)$ ($\Psi_C^{(b)}\in\R^{N\times r}$), $X_C=Q_j Y_C=D_{\mathrm{opt}}\Psi_C$ written $v_i c_C^T+\Delta X_C$ ($c_C=X_C^T v_i$), dark subspace $\Lcal_{\mathrm{dark}}:=\ker(\Pi_i D_{\mathrm{opt}}|_{\ran\Psi_C})$, and the $r\times r$ sheet-amplitude matrix $W_C:=\col(v_i^T\Psi_C^{(1)},\dots,v_i^T\Psi_C^{(r)})$. Put $\tau_r:=\norm{\Scal^r\Psi_C}_F=\norm{K_j^r Y_C}_F$, $\eps_C:=\norm{(I-E_i^{(0)})\Psi_C}_F$, $\delta_{\mathrm{sheet}}:=\eps_C^2+\tau_r^2$, and $\rho_{\mathrm{cons}}:=\sqrt{r}\,\delta_{\mathrm{sheet}}+\sqrt{m-r}\,\tau_r$.

\begin{theorem}[Orthogonal $r$-sheet saturation and sheet-interference formula]\label{thm:sheet-saturation}
The matrix $W_C\in\R^{r\times r}$ obeys the bilateral near-orthogonality bounds
\begin{equation}\label{eq:WC-orth}
  0 \preceq I_r - W_C^T W_C \preceq \delta_{\mathrm{sheet}} I_r, \qquad 0 \preceq I_r - W_C W_C^T \preceq \delta_{\mathrm{sheet}} I_r,
\end{equation}
so every leading sheet $1\le b\le r$ saturates to unit energy along $v_i$, obeying $1-\delta_{\mathrm{sheet}}\le\norm{v_i^T\Psi_C^{(b)}}_2^2\le 1$ and $\norm{\Psi_C^{(b)}}_F^2\in[1-\delta_{\mathrm{sheet}},\,1+\delta_{\mathrm{sheet}}]$. \mbox{Setting}~the vector $\mathbf{1}_r:=(1,\dots,1)^T\in\R^r$, the signed physical amplitudes along $v_i$ obey
\begin{equation}\label{eq:sheet-interference}
  c_C^T = \mathbf{1}_r^T W_C + t_C^T, \qquad \norm{t_C}_2 \le \sqrt{m-r}\,\tau_r,
\end{equation}
so each ghost $x_\ell=\bigl(\sum_{b=1}^r (W_C)_{b,\ell}\bigr)v_i+(t_C)_\ell v_i+\Delta x_\ell$ reflects constructive or destructive interference of its orthogonal sheet amplitudes $(W_C)_{1,\ell},\dots,(W_C)_{r,\ell}$.
\end{theorem}

\Cref{thm:sheet-saturation} (Appendix~\ref{app:proofs}) yields an explicit sheet-resolved formula, quantitative defects, squared-norm conservation, and a no-total-cancellation floor (advancing the isolated-cluster analysis of \cite[eqs.~(3.28)--(3.29), pp.~244--245]{Paige1980}).

\begin{theorem}[Universal squared-norm conservation and $\sqrt{r}$ bright-state amplification]\label{thm:energy-conservation}
Whenever $\delta_{\mathrm{sheet}}<1$, the amplitude norm and leading singular value satisfy
\begin{equation}\label{eq:energy-cons}
  \bigl|\norm{c_C}_2 - \sqrt{r}\bigr| \le \rho_{\mathrm{cons}}, \qquad \bigl|\sigma_1(X_C) - \sqrt{r}\bigr| \le \rho_{\mathrm{cons}} + \norm{\Delta X_C}_2,
\end{equation}
and the total squared physical norm $\sum_{\ell=1}^r\norm{x_\ell}_2^2=\norm{c_C}_2^2+\norm{\Delta X_C}_F^2$ satisfies
\begin{equation}\label{eq:sum-norms-r}
  \bigl(\max(0,\sqrt{r}-\rho_{\mathrm{cons}})\bigr)^2
  \le \sum_{\ell=1}^r \norm{x_\ell}_2^2
  \le (\sqrt{r}+\rho_{\mathrm{cons}})^2 + \norm{\Delta X_C}_F^2.
\end{equation}
\end{theorem}
\begin{proof}
By \cref{eq:WC-orth}, $\sqrt{r}(1-\delta_{\mathrm{sheet}})\le\norm{\mathbf{1}_r^T W_C}_2\le\sqrt{r}$. The triangle inequality on \cref{eq:sheet-interference} gives the first bound in \cref{eq:energy-cons}; \cref{cor:svd-extract} implies that $\sigma_1(X_C)$ lies between $\norm{c_C}_2$ and $\norm{c_C}_2+\norm{\Delta X_C}_2$, yielding the second, and substituting into $\sum_{\ell=1}^r\norm{x_\ell}_2^2=\norm{c_C}_2^2+\norm{\Delta X_C}_F^2$ proves \cref{eq:sum-norms-r}.
\end{proof}

\begin{corollary}[No total cancellation and bright SVD error floor]\label{cor:no-cancel}
If~$\delta_{\mathrm{sheet}}<1$, then $\max_{1\le\ell\le r}\norm{x_\ell}_2\ge 1-\rho_{\mathrm{cons}}/\sqrt{r}$ (strictly positive whenever $\rho_{\mathrm{cons}}<\sqrt{r}$, precluding total cancellation); whenever $\rho_{\mathrm{cons}}<\sqrt{r}$, the leading left singular vector $u_1$ of $X_C$ satisfies $\sin\angle(u_1,v_i)\le\norm{\Delta X_C}_2/(\sqrt{r}-\rho_{\mathrm{cons}})$.
\end{corollary}
\begin{proof}
By \cref{eq:energy-cons,eq:sum-norms-r}, $\max_\ell\norm{x_\ell}_2\ge r^{-1/2}\norm{c_C}_2\ge 1-\rho_{\mathrm{cons}}/\sqrt{r}$, and \cref{eq:svd-extract} with $\sigma_1(X_C)\ge\sqrt{r}-\rho_{\mathrm{cons}}$ gives the angle bound.
\end{proof}

\begin{theorem}[Explicit bright uniform state and zero-sum dark subspace]\label{thm:bright-dark-sheets}
Set~$\psi_{\mathrm{unif}}:=r^{-1/2}\sum_{b=1}^r (e_b\otimes v_i)\in\Hh_0$ and $\Zcal_r:=\bigl\{\sum_{b=1}^r a_b(e_b\otimes v_i):\sum_{b=1}^r a_b=0\bigr\}$ with orthogonal projection $\Pi_{\Zcal_r}$. Whenever $c_C\ne 0$ and $\delta_{\mathrm{sheet}}<1$, the unit bright state $\psi_{\mathrm{bright}}:=\Psi_C(c_C/\norm{c_C}_2)$ obeys
\begin{equation}\label{eq:bright-unif}
  \ip{\psi_{\mathrm{unif}}}{\psi_{\mathrm{bright}}} \ge 1 - \delta_{\mathrm{sheet}} - 2\sqrt{\frac{m-r}{r}}\,\tau_r,
\end{equation}
and every unit dark state $\psi\in\Lcal_{\mathrm{dark}}$ satisfies $\norm{(I-\Pi_{\Zcal_r})\psi}_2\le\bigl(\eps_C^2+(m/r)\tau_r^2\bigr)^{1/2}$ (proved in Appendix~\ref{app:proofs}).
\end{theorem}

\begin{remark}[Role of the lifted theory in cluster SVD extraction]\label{rem:svd-role}
\mbox{Bounding}~the leakage $\norm{\Delta X_C}_F$ from $AX_C-X_C\Theta_C={F(:,1:j)}Y_C+q_{j+1}\zeta_C^T$ (\cref{eq:DeltaXc-F}, cf.\ \cite[Theorem~7, sec.~7.6, p.~42]{Sinha}) and deriving \cref{eq:svd-extract} require only linear algebra in $\R^N$, which permits small norms $\nu_\ell=\norm{x_\ell}_2\ll 1$ and cannot exclude simultaneous cancellation ($\sigma_1(X_C)\approx 0$). The lifted sheet theory supplies three guarantees beyond $\R^N$ bounds: orthogonal saturation ($W_C^T W_C\approx I_r$, \cref{thm:sheet-saturation}) explains small $\nu_\ell$ as alignment with $\Zcal_r$ (\cref{thm:bright-dark-sheets}); near-orthogonality certifies $\sigma_1(X_C)\approx\sqrt{r}$ (\cref{thm:energy-conservation}) and the denominator-protected floor of \cref{cor:no-cancel}; and, whereas the leading left singular vector $u_1\in\R^N$ approximates $v_i$, projecting $X_C^T X_C w_1=\sigma_1(X_C)^2 w_1$ onto $c_C^\perp$ shows that a leading unit right singular vector $w_1$ of \emph{unnormalized} $X_C$ ($c_C\ne 0$) satisfies $\sin\angle(w_1,c_C)\le\norm{\Delta X_C}_2^2/\sigma_1(X_C)^2$, quantifying how accurately the lifted state $\Psi_C w_1$ recovers $\psi_{\mathrm{bright}}=\Psi_C(c_C/\norm{c_C}_2)\approx\psi_{\mathrm{unif}}$ (up to sign) while automatically down-weighting small-norm dark ghosts, whereas column normalization would destroy sheet orthogonality and amplify leakage by $1/\nu_\ell$. Within an identified Ritz cluster, tridiagonal residuals $\zeta_\ell$ therefore serve as a convergence filter without discarding small-norm ghosts.
\end{remark}

\begin{remark}[Arbitrary multiplicity $m_i\ge 1$ and the Gram trace identity]\label{rem:mult-energy}
For~arbitrary $m_i\ge 1$, $R_j:=\triu(Q_j^T Q_j,1)$, and $R_C:=Y_C^T R_j Y_C$, applying Paige's Gram splitting \cite[eq.~(2.17), p.~239]{Paige1980} ($Q_j^T Q_j=I_j+R_j+R_j^T$ after column normalization; cf.\ the single-vector relation \cite[eq.~(3.17), p.~242]{Paige1980}) to $Y_C$ and taking the trace gives
\begin{equation}\label{eq:trace-energy}
  \sum_{\ell=1}^r \norm{x_\ell}_2^2 = \tr(X_C^T X_C) = \tr(I_r + R_C + R_C^T) = r + 2\tr(R_C).
\end{equation}
When $r\ge m_i$, \cref{eq:trace-energy} and \cref{thm:rank-collapse} imply that $\sum_{p=1}^{m_i}\sigma_p(X_C)^2$ equals $r+2\tr(R_C)$ minus $\sum_{p=m_i+1}^r\sigma_p(X_C)^2$ (zero-padded if $r>N$): for $|\tr(R_C)|\ll 1$, $\norm{X_C}_F^2\approx r$ tracks ghost count $r$, while with excited eigenspace dimension $h:=\rank(X_C^{\mathrm{core}})\le m_i$, the singular-value count of $X_C$ exceeding $\tau$ detects the excited rank $h$ whenever $\norm{\Delta X_C}_2<\tau<\sigma_h(X_C^{\mathrm{core}})-\norm{\Delta X_C}_2$ ($h\ge 1$, or $\tau>\norm{\Delta X_C}_2$ if $h=0$; reaching full physical multiplicity $h=m_i$ when all $m_i$ directions are excited, e.g.\ under \cref{thm:block-saturation}\textup{(iii)}; \cref{sec:exp-ghost-sheets}).
\end{remark}

\section{Extension to variable-block Lanczos and balanced multi-sheet saturation}\label{sec:block}
Formulating the lifted framework in terms of orthonormal block subspaces extends \cref{sec:framework,sec:constructive,sec:necessary-alpha,sec:ghosts} cleanly to variable-block symmetric Lanczos on the same core $(\Hh_0,\Acal_0,\{E_i^{(0)}\}_{i=1}^s)$.

Fix a nonterminated $k$-step variable-block run with block sizes $p_1,\dots,p_m\ge 1$ ($m:=k+1$) and cumulative dimensions $M_j:=\sum_{\ell=1}^j p_\ell$ ($1\le j\le m$, $M:=M_m$). Replace each full-column-rank stored block $\widehat V_j\in\R^{N\times p_j}$ spanning $\ran(\widehat V_j)\subseteq\R^N$ by its symmetric polar orthonormalization $V_j:=\widehat V_j(\widehat V_j^T\widehat V_j)^{-1/2}$ ($V_j^T V_j=I_{p_j}$, reducing to $q_j$ when $p_j=1$; cf.\ \cite[Section~7.4, p.~37]{Sinha}), and set $Q:=[V_1,\dots,V_m]\in\R^{N\times M}$ with prefixes $Q_j:=[V_1,\dots,V_j]\in\R^{N\times M_j}$ ($1\le j\le k$). Let $T_k\in\R^{M_k\times M_k}$ be the symmetric block-tridiagonal matrix with symmetric diagonal blocks $T_{j,j}\in\R^{p_j\times p_j}$ and full-row-rank off-diagonal blocks $B_j\in\R^{p_{j+1}\times p_j}$ ($1\le j\le k$, $B_0:=0$). With~$T_j:={T_k(1:M_j,1:M_j)}$, trailing-block inclusion $\iota_j:\R^{p_j}\to\R^{M_j}$ (reducing to $e_j$ when $p_\ell\equiv 1$), $\Tb:=\col(T_k,B_k\iota_k^T)\in\R^{M\times M_k}$, and $Z_M:=\left[\begin{smallmatrix}T_k & \iota_k B_k^T\\ B_k\iota_k^T & 0\end{smallmatrix}\right]\in\R^{M\times M}$, the physical residual keeps the exact form $F:=AQ_k-Q\Tb$.

\Cref{def:lifted-be} and \cref{lem:core-id} extend verbatim via a lifted isometry $\Phi_+:\R^M\to\Hh_0$, written blockwise as $[\Phi_{[1]},\dots,\Phi_{[m]}]$ ($\ran(\Phi_+)=\bigoplus_{j=1}^m\ran(\Phi_{[j]})$, with prefixes $\Phi_j$ equal to ${\Phi_+(:,1:M_j)}$), obeying $\Acal\Phi_k=\Phi_+\Tb$ (so $\Acal\Phi_j=\Phi_j T_j+\Phi_{[j+1]}B_j\iota_j^T$), $D\Phi_+=Q$, and $DE_i^{(0)}=\Pi_i D$. \mbox{Splitting}~$Q^T Q=I_M+R+R^T$ with $R\in\R^{M\times M}$ strictly \emph{block} upper triangular ($V_a^T V_b$ for $1\le a<b\le m$, zero for $a\ge b$) yields $R^m=0$ independently of $p_1,\dots,p_m$. \mbox{Putting}~$\Gamma:=(I_M+R)^{-1}$ and $K:=I_M-\Gamma=R\Gamma$ ($K^m=0$), and setting $U_+:=\col(Q\Gamma,\dots,Q\Gamma K^{m-1})$ in $\R^{Nm\times M}$, $U:={U_+(:,1:M_k)}$, and $E:=A_0 U-U_+\Tb$ ($A_0:=I_m\otimes A$) on the \emph{same} $m=k+1$ sheets gives the following variable-block transfer theorem (proved in Appendix~\ref{app:proofs}).

\begin{theorem}[Variable-block minimal lift, lower bounds, and sheet shift]\label{thm:block-lift}
For~every nonterminated $k$-step variable-block trajectory $(T_k,B_k,Q)$:
(i)~On $m=k+1$ sheets of $(\Hh_0,\Acal_0)$, $U_+^T U_+=I_M$, $D_{\mathrm{sum}}U_+=Q$, $\Phi_{\mathrm{opt},[1]}=\col(V_1,0,\dots)$ depends only on $V_1$, and Davis's completion $\Delta_{\mathrm{opt}}$ (\cref{eq:Delta-opt} with $G:=U^T E=G^T$) yields an admissible realization $(\Bcal_{\mathrm{opt}},\Phi_{\mathrm{opt}},D_{\mathrm{opt}})$ attaining the minimal perturbation norm $\alpha_{\mathrm{opt}}:=\norm{E}_2$ for the specified stacked frame $\Phi_{\mathrm{opt}}$, at rank at most $2M_k$ and observation norm $\kappa_{\mathrm{opt}}=\sqrt{m}=\sqrt{k+1}$, preserving $B_k$ unchanged. \mbox{Moreover,}~\cref{cor:cont-spec} extends with $\Kcal_0:=\Kcal(B_{\mathrm{opt}},\ran\Phi_{\mathrm{opt},[1]})$ (in particular, whenever some unit $\phi_{\mathrm{end}}\in\ran(\Phi_{\mathrm{opt},[m]})$ obeys $\norm{N_0^*\phi_{\mathrm{end}}}_2<1$ at exact $\alpha=\alpha_{\mathrm{opt}}>0$, or unconditionally for any $\alpha>\alpha_{\mathrm{opt}}$), yielding a coupled realization with $\ran(\Phi_{\mathrm{opt},[1]})\not\subseteq\Hh_{\mathrm{pp}}(\Acal_{\mathrm{coup}})$ and non-terminating exact block Lanczos continuation.
(ii)~Every admissible variable-block realization $(\Bcal,\Phi_+,D)$ of norm $\alpha\ge 0$ obeys $\alpha\ge\max\{\norm{F}_2/\norm{D},\,\underline\alpha_{\mathrm{sv}}\}$ with $\underline{I}_{M_k}:=\col(I_{M_k},0)\in\R^{M\times M_k}$ (omitting the gap max if $s=1$):
\begin{equation}\label{eq:block-ritz-lb}
\begin{aligned}
  \underline\alpha_{\mathrm{sv}} &:= \max\!\Bigl\{0,\;\lambda_{\max}(T_k)-\lambda_s,\;\lambda_1-\lambda_{\min}(T_k),\;\sigma_{\max}(\Tb-\mu_{\mathrm{out}}\underline{I}_{M_k})-R_{\mathrm{out}},\\
  &\qquad\qquad \max_{1\le i\le s-1}\bigl(R_i-\sigma_{\min}(\Tb-\mu_i\underline{I}_{M_k})\bigr)\Bigr\}\\
  &\ge \underline\alpha_{\mathrm{Ritz}} := \max\!\Bigl\{0,\;\max_{1\le j\le k}\,\max_{\substack{T_j y=\theta y\\ \norm{y}=1}}\bigl(\dist(\theta,\spec A) - \norm{B_j\iota_j^T y}_2\bigr)\Bigr\},
\end{aligned}
\end{equation}
and whenever $k\ge s$ (with $B_1,\dots,B_s$ of full row rank),
\begin{equation}\label{eq:block-pmin-lb}
  \alpha\max_{1\le i\le s}\prod_{\ell\ne i}\bigl(|\lambda_\ell-\lambda_i|+\alpha\bigr) \ge \norm{P_{\min}(Z_M)\col(I_{p_1},0)}_2 \ge \norm{B_s\cdots B_1}_2 > 0.
\end{equation}
(iii)~For any $r$-eigenvalue Ritz cluster $C\subseteq\{1,\dots,M_j\}$ of $T_j$ ($T_j Y_C=Y_C\Theta_C$, $Y_C^T Y_C=I_r$, $\Psi_C:=\Phi_j Y_C$, $X_C:=Q_j Y_C=D\Psi_C$, $Z_C:=B_j\iota_j^T Y_C\in\R^{p_{j+1}\times r}$), \cref{lem:lifted-trapping,thm:rank-collapse,thm:bright-dark,cor:svd-extract} hold verbatim with $\norm{\zeta_C}_2$ replaced by $\norm{Z_C}_2$ (spectral) and $\norm{Z_C}_F$ (Frobenius). On $(\Phi_{\mathrm{opt}},D_{\mathrm{opt}})$, putting $K_j:={K(1:M_j,1:M_j)}$ and $K_{[j+1]}:={K(1:M_j,M_j+1:M_{j+1})}$, and defining $E_j^{\mathrm{pad}}$ as $\col({E(:,1:M_j)},0,\dots)$, yields $\Scal\Phi_j=\Phi_j K_j$, $\Scal\Phi_{[j+1]}=\Phi_j K_{[j+1]}$, $\norm{\Scal^b\Psi_C}_F=\norm{K_j^b Y_C}_F$ ($b\ge 1$), \cref{eq:K21-bound} with $\norm{Z_C}_F$ in place of $\norm{\zeta_C}_2$, and
\begin{equation}\label{eq:block-K-comm}
  K_j T_j - T_j K_j + K_{[j+1]} B_j \iota_j^T = \Phi_j^*\bigl(E_j^{\mathrm{pad}}K_j - \Scal E_j^{\mathrm{pad}}\bigr).
\end{equation}
\end{theorem}

Whereas \v{S}imonov\'a and Tich\'y \cite[Abstract]{SimonovaTichy2025} extend Greenbaum's continuation under sufficient conditions whose universal satisfiability remains open, and Sinha \cite[Section~7.4, Theorem~6, eq.~(111), and Corollary~5]{Sinha} builds a $k$-sheet zero-block lift whose block sum recovers every processed block $V_1,\dots,V_k$ by telescoping (though not stated explicitly) while leaving the trailing block contractive so re-factorization can alter $B_k$ (and $k$-sheet summation does not generally recover $V_{k+1}$), our $m=k+1$ Davis lift preserves $(T_k,B_k,Q)$---including the trailing block---isometrically at fixed-frame minimal $\alpha_{\mathrm{opt}}$ with lower bounds and \cref{eq:block-K-comm}. Counting~$r=qm_i$ Ritz values with block widths $p_j\ge m_i$ does not alone guarantee excitation of all $m_i$ physical eigenspace directions; \cref{thm:block-saturation} (Appendix~\ref{app:proofs}) establishes conditional balanced $q$-sheet saturation under small localization and $q$-sheet tail defects $\eps_C,\tau_q$, where $\rho_{\mathrm{cons},q}<\sqrt{q}$ ensures full excited rank ($\sigma_{m_i}(X_C)>0$) while accurate physical eigenspace recovery additionally requires small $\norm{\Delta X_C}_2/(\sqrt{q}-\rho_{\mathrm{cons},q})$.

\begin{theorem}[Balanced $q$-sheet saturation for arbitrary multiplicity $m_i\ge 1$]\label{thm:block-saturation}
On $(\Phi_{\mathrm{opt}},D_{\mathrm{opt}})$ of \cref{thm:block-lift} (including $p_\ell\equiv 1$), fix an eigenvalue $\lambda_i$ of multiplicity $m_i=\rank\Pi_i\ge 1$ and eigenspace $\Vcal_i=\ran\Pi_i$, and let $C\subseteq\{1,\dots,M_j\}$ be a cluster of $T_j$ of size $r=qm_i$ ($1\le q\le m$). Setting $\bar{e}_q:=q^{-1/2}\sum_{b=1}^q e_b\in\ell^2(\N)$, define the three $q$-sheet subspaces of $\Hh_0$:
\begin{equation}\label{eq:block-subspaces}
  \Hh_{q,i} := \mathrm{span}\{e_1,\dots,e_q\}\otimes\Vcal_i, \quad
  \mathcal{U}_{q,i} := \mathrm{span}\{\bar{e}_q\}\otimes\Vcal_i, \quad
  \Zcal_{q,i} := \Hh_{q,i}\ominus\mathcal{U}_{q,i},
\end{equation}
with orthogonal projections $\Pi_{q,i}$, $\Pi_{\mathcal{U}_{q,i}}=(\bar{e}_q\bar{e}_q^*)\otimes\Pi_i$, and $\Pi_{\Zcal_{q,i}}=\Pi_{q,i}-\Pi_{\mathcal{U}_{q,i}}$. Let $P_{q,i}:\R^r\to\Hh_0$ be any isometry onto $\Hh_{q,i}$, set $W_C:=P_{q,i}^*\Psi_C\in\R^{r\times r}$, $\tau_q:=\norm{\Scal^q\Psi_C}_F=\norm{K_j^q Y_C}_F$, $\eps_C:=\norm{(I-E_i^{(0)})\Psi_C}_F$ ($0$ if $s=1$), $\delta_{\mathrm{sheet},q}:=\eps_C^2+\tau_q^2$, and $\rho_{\mathrm{cons},q}:=\sqrt{q}\,\delta_{\mathrm{sheet},q}+\sqrt{m-q}\,\tau_q$. Then:
(i)~$0\preceq I_r-W_C^T W_C\preceq\delta_{\mathrm{sheet},q}I_r$ and $0\preceq I_r-W_C W_C^T\preceq\delta_{\mathrm{sheet},q}I_r$, so every leading sheet $1\le b\le q$ obeys $m_i-\delta_{\mathrm{sheet},q}\le\norm{\Pi_i\Psi_C^{(b)}}_F^2\le m_i$ and $\norm{\Psi_C^{(b)}}_F^2\in[m_i-\delta_{\mathrm{sheet},q},\,m_i+\delta_{\mathrm{sheet},q}]$.
(ii)~For $\delta_{\mathrm{sheet},q}<1$, each leading singular value $1\le p\le m_i$ of $X_C$ amplifies by $\sqrt{q}=\sqrt{r/m_i}$,
\begin{equation}\label{eq:block-sv-amp}
  \bigl|\sigma_p(X_C) - \sqrt{q}\bigr| \le \rho_{\mathrm{cons},q} + \norm{\Delta X_C}_2, \qquad \sigma_{m_i}(X_C) \ge \sqrt{q} - \rho_{\mathrm{cons},q},
\end{equation}
total squared physical norm conserves $r=qm_i$ via
\begin{equation}\label{eq:block-energy}
  m_i\bigl(\max(0,\sqrt{q}-\rho_{\mathrm{cons},q})\bigr)^2 \le \sum_{\ell=1}^r\norm{x_\ell}_2^2 \le m_i(\sqrt{q}+\rho_{\mathrm{cons},q})^2 + \norm{\Delta X_C}_F^2,
\end{equation}
and $\max_{1\le\ell\le r}\norm{x_\ell}_2\ge 1-\rho_{\mathrm{cons},q}/\sqrt{q}$.
(iii)~For $\rho_{\mathrm{cons},q}<\sqrt{q}$, the leading $m_i$ left singular vectors $U_{m_i}$ of $X_C$ obey $\norm{(I-\Pi_i)U_{m_i}}_2\le\norm{\Delta X_C}_2/(\sqrt{q}-\rho_{\mathrm{cons},q})$, $\dim\Lcal_{\mathrm{bright}}=m_i=\dim\mathcal{U}_{q,i}$, $\dim\Lcal_{\mathrm{dark}}=(q-1)m_i=\dim\Zcal_{q,i}$, and the bright and dark lifted subspaces align simultaneously with $\mathcal{U}_{q,i}$ and $\Zcal_{q,i}$:
\begin{equation}\label{eq:block-subspace-align}
  \max\Bigl\{\norm{\Pi_{\Lcal_{\mathrm{bright}}} - \Pi_{\mathcal{U}_{q,i}}}_2,\; \norm{\Pi_{\Lcal_{\mathrm{dark}}} - \Pi_{\Zcal_{q,i}}}_2\Bigr\} \le \Bigl(\eps_C^2 + \frac{m}{q}\tau_q^2\Bigr)^{\!1/2}.
\end{equation}
\end{theorem}

Setting $m_i=1$ ($q=r$) in \cref{thm:block-saturation} (with the canonical sheet-sum decomposition in Appendix~\ref{app:proofs}) recovers \cref{thm:sheet-saturation,thm:energy-conservation,cor:no-cancel}, gives under $\rho_{\mathrm{cons},r}<\sqrt{r}$ the unsigned subspace-alignment counterpart of \cref{thm:bright-dark-sheets} (whose signed overlap holds more generally for $c_C\ne 0$, $\delta_{\mathrm{sheet}}<1$), and extends Remark~\ref{rem:svd-role} to recovery of the leading $m_i$-dimensional left singular subspace, whereas unbalanced clusters ($r$ not a multiple of $m_i$, such as $m_i=2,r=5$ in \cref{sec:exp-ghost-sheets}) still satisfy \cref{thm:rank-collapse} and \cref{eq:trace-energy} without uniform per-sheet saturation.

\section{Numerical experiments}\label{sec:experiments}
We validate two-sided backward-error tightness (\cref{thm:minimal-Q,thm:necessary-alpha,thm:minpoly-lb}), lifted ghost-eigenvector geometry (\cref{sec:ghosts}), and the variable-block extension (\cref{sec:block}) primarily in unreorthogonalized IEEE binary32 Lanczos ($u=2^{-24}\approx 6.0\times 10^{-8}$), evaluated in binary64 together with 60-digit interval and exact rational arithmetic for minimal-polynomial bounds.

\subsection{Two-sided tightness across challenging spectra, horizons, and precisions}\label{sec:exp-hard}
We test four classical spectra (NumPy seed $20261122$) together with a horizon sweep up to $k=8N$:
(i)~the \emph{Greenbaum--Strako\v{s} graded spectrum} \cite[Section~4, p.~498]{MeurantStrakos2006} (with endpoint-consistent sign), $\lambda_i=0.1+\frac{i-1}{N-1}(100-0.1)\rho^{N-i}$ with $\rho=0.8$ ($\kappa(A)=1000$), at $N=24,k=48$ and $N=16,k\in\{16,32,64,128\}$;
(ii)~a \emph{symmetric indefinite dense matrix} ($N=20,k=40$) with target eigenvalues $\{\pm 0.5,\allowbreak\pm 1,\allowbreak\pm 2,\allowbreak\pm 3,\allowbreak\pm 5,\allowbreak\pm 7,\allowbreak\pm 10,\allowbreak\pm 15,\allowbreak\pm 25,\allowbreak\pm 50\}$ rotated by a random orthogonal matrix and stored in binary32 (evaluated against the exact eigenvalues of the stored matrix);
(iii)~the \emph{Wilkinson tridiagonal matrix $W_{21}^+$} ($N=21,k=42$, diagonal $|10,9,\dots,1,0,1,\dots,10|$, unit off-diagonals, $\norm{A}_2\approx 10.75$, top pairs separated by $\approx 7.1\times 10^{-14}\ll u$); and
(iv)~\emph{exact repeated eigenvalues ($s=12<N=20$)}, $A=U_{20}\diag(\lambda)U_{20}^T$ with exact binary32 block-Hadamard $U_{20}=I_5\otimes(H_4/2)$ and $s=12$ distinct eigenvalues ($1,2,3,4,5,7,10,50$ of multiplicity $2$; $15,20,35,100$ simple); at $k=15$ ($s\le k<N$), the degree-$N$ characteristic polynomial fails to apply, yet \cref{eq:alpha-pa-lb} yields $\norm{P_{\min}(Z_{16})e_1}_2\approx 5.1\times 10^{14}\ge\beta_1\cdots\beta_{12}\approx 4.4\times 10^{11}$, certifying $\alpha\ge 3.1\times 10^{-7}$.

\begin{figure}[tbp]
  \centering
  \includegraphics[width=0.98\textwidth]{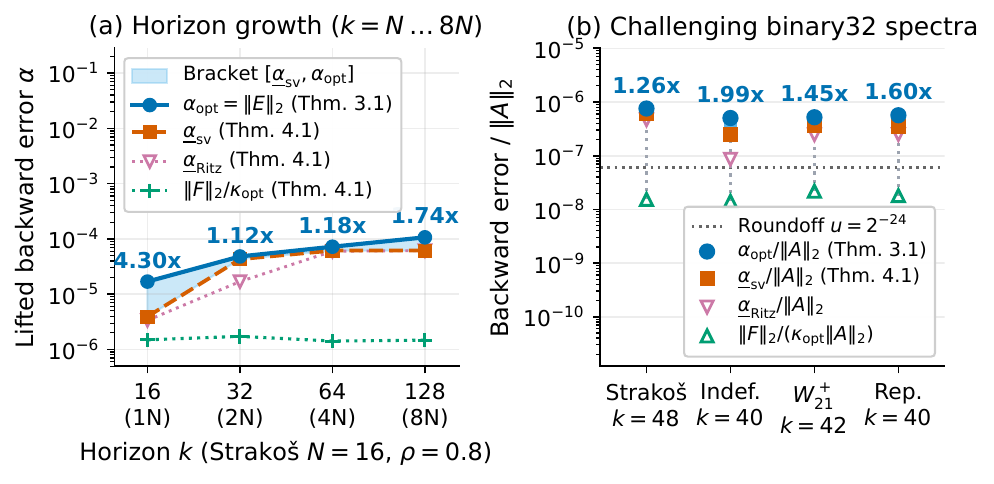}
  \caption{(a)~Horizon growth on the Greenbaum--Strako\v{s} matrix ($N=16$, $\rho=0.8$, binary32) for $k\in\{16,32,64,128\}$: minimal $\alpha_{\mathrm{opt}}=\norm{E}_2$ (\cref{thm:minimal-Q}) stays within $1.12\times$--$4.31\times$ of $\underline\alpha_{\mathrm{sv}}$ (\cref{thm:necessary-alpha}, tightening $\underline\alpha_{\mathrm{Ritz}}$) even as $\norm{Q^T Q-I}_2$ reaches $16.0$. (b)~Normalized two-sided brackets across four challenging binary32 spectra, with tightness ratios $\alpha_{\mathrm{opt}}/\underline\alpha_{\mathrm{sv}}$ annotated.}
  \label{fig:hard}
\end{figure}

As shown in \cref{fig:hard}, across all four spectra ($\norm{Q^T Q-I}_2\in[3.22,5.28]$), $\alpha_{\mathrm{opt}}$ remains at round-off scale ($7.6\times 10^{-5}$, $2.5\times 10^{-5}$, $5.6\times 10^{-6}$, and $5.7\times 10^{-5}$, i.e., $5.0\times 10^{-7}$--$7.6\times 10^{-7}$ times $\norm{A}_2$, with Chen's $\norm{\Delta_0}_2$ exceeding $\alpha_{\mathrm{opt}}$ by $5\%$--$13\%$) and within $1.26\times$--$1.99\times$ of $\underline\alpha_{\mathrm{sv}}$ (versus $1.62\times$--$5.85\times$ for $\underline\alpha_{\mathrm{Ritz}}$). On the Strako\v{s} $N=16$ sweep up to $k=128=8N$ ($\norm{Q^T Q-I}_2=16.0$, $\kappa_{\mathrm{opt}}=\sqrt{129}\approx 11.36$), $\alpha_{\mathrm{opt}}$ grows modestly from $1.7\times 10^{-5}$ to $1.1\times 10^{-4}$ while the run-specific ratio $\alpha_{\mathrm{opt}}/\underline\alpha_{\mathrm{sv}}$ tightens from $4.30\times$ to $1.12\times$ ($k=32$), $1.18\times$ ($k=64$), and $1.74\times$ ($k=128$). On the stored 24-step diagonal binary32 benchmark of~\cite[Section~7.1]{Knyazev2026Plato}, $A=\diag(1,2,3,4,5,7,10,15,20,35,50,100)$ (seed $20261116$, $\norm{Q^T Q-I}_2=3.00$, $\kappa_{\mathrm{opt}}=5$), independent outward ball arithmetic certifies both $0.36<\norm{N_0^*\phi_{25}}_2<0.38<1$ (rigorously verifying the exact-$\alpha_{\mathrm{opt}}$ continuous-coupling hypothesis of \cref{cor:cont-spec}\textup{(ii)}, while 40-site finite-truncation Legendre and full-band Chebyshev-II floating-point norm checks match $\alpha_{\mathrm{opt}}$ to $10^{-12}$ and $10^{-8}$) and, using a trial vector in the $(20,35)$ spectral gap,
\begin{equation}\label{eq:bench-cert}
  8.08\times 10^{-6} < \alpha_* \le \alpha_{\mathrm{opt}} < 2.019\times 10^{-5}, \qquad \frac{\alpha_{\mathrm{opt}}}{\alpha_*} < 2.50,
\end{equation}
where $\alpha_*$ is the unrestricted \cref{def:lifted-be} infimum for this run (improving on $\underline\alpha_{\mathrm{Ritz}}\approx 5.1\times 10^{-6}$ and the exact-rational minimal-polynomial floor $\alpha\ge 1.1\times 10^{-6}$ from $\norm{P_{\min}(Z_{25})e_1}_2\approx 1.8\times 10^{15}$). Across the 18-configuration (54-trajectory) multi-precision sweep of~\cite[Section~7.2]{Knyazev2026Plato} ($N\in\{8,16,32\}$, $k=2N$, diagonal and dense Hadamard) in simulated nearest-rounded binary arithmetic with significand precisions $p\in\{11,24,53\}$ bits (unbounded exponent range), $\alpha_{\mathrm{opt}}$ scales linearly with $u=2^{-p}$ over 12 orders of magnitude ($\alpha_{\mathrm{opt}}/(u\norm{A}_2)\in[2.26,23.02]$), with $\norm{\Delta_0}_2$ exceeding $\alpha_{\mathrm{opt}}$ by $3\%$--$14\%$, and stays within $1.19\times$--$3.78\times$ of $\underline\alpha_{\mathrm{sv}}$ (versus $1.70\times$--$6.11\times$ for $\underline\alpha_{\mathrm{Ritz}}$).

\subsection{Ghost-eigenvector geometry and block Lanczos verification}\label{sec:exp-ghost-sheets}
\begin{figure}[tbp]
  \centering
  \includegraphics[width=0.92\textwidth]{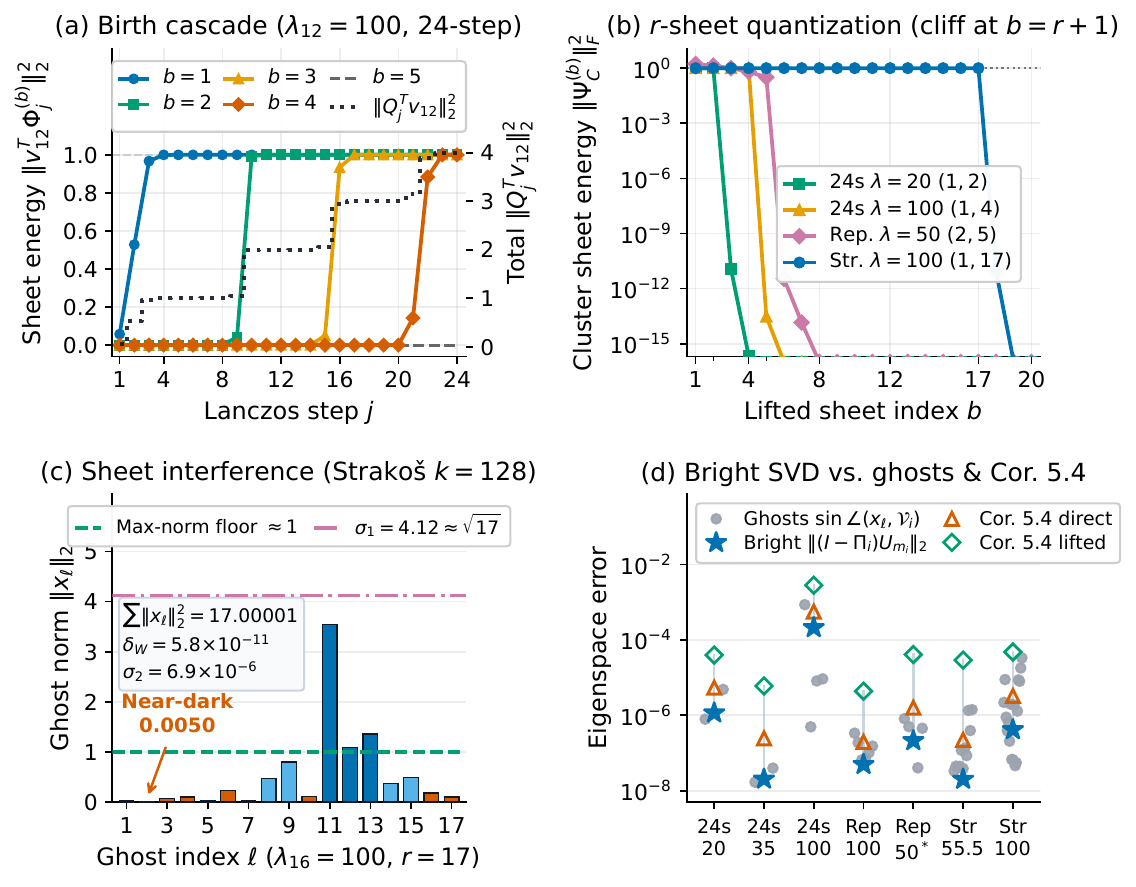}
  \caption{Lifted ghost-eigenvector geometry (\cref{sec:ghosts}). (a)~Sheet-filling cascade for $\lambda_{12}=100$ (24-step benchmark): sheets $b=1,\dots,4$ saturate sequentially to unit energy with the integer plateaus of $\norm{Q_j^T v_{12}}_2^2$, while plotted sheet-$5$ energy stays below $5.5\times 10^{-11}$. (b)~Sharp $r$-sheet quantization with unit-energy saturation on simple-eigenvalue curves ($10$- to $14$-order drops at $b=r+1$; unbalanced $m_i=2,r=5$ drops at $b=6$). (c)~Ghost norms $\norm{x_\ell}_2$ on Strako\v{s} $\lambda_{16}=100$ ($k=128,r=17$) spanning $[0.0050,3.55]$ with max-norm floor $\approx 1$, conserving $\sum_{\ell=1}^{17}\norm{x_\ell}_2^2=17.00001$ and $\sigma_1(X_C)=4.12\approx\sqrt{17}$. (d)~Bright SVD errors $\norm{(I-\Pi_i)U_{m_i}}_2$ versus individual ghost angles and both \cref{cor:svd-extract} bounds ($50^*$ has $m_i=2$).}
  \label{fig:ghost-sheets}
\end{figure}

We~validate \cref{sec:ghosts} on the 24-step benchmark ($N=12,k=24$), the repeated-eigenvalue run ($s=12<N=20,k=40$), and the Strako\v{s} run ($N=16,k=128$) (\cref{fig:ghost-sheets} and \cref{tab:ghost-sheets}), followed by a binary32 block Lanczos verification of \cref{sec:block}.

\begin{table}[tbp]
  \centering
  \scriptsize
  \setlength{\tabcolsep}{1.7pt}
  \caption{Verified ghost-cluster geometry (\cref{sec:ghosts}) across simple ($m_i=1$) and multiplicity-$2$ ($m_i=2$) clusters: norm range, $\sum_{\ell=1}^r\norm{x_\ell}_2^2$, $\sigma_{1:m_i}(X_C)$, $\sigma_{m_i+1}(X_C)$, $\tau_r=\norm{K_k^r Y_C}_F$, $\delta_W:=\norm{I_r-W_C^T W_C}_2$ (for $m_i=2$, $|\tr(R_C)|=3.3\cdot 10^{-6}$), and bright SVD error $\norm{(I-\Pi_i)U_{m_i}}_2$ versus worst individual ghost sine.}
  \label{tab:ghost-sheets}
  \begin{tabular}{@{}lccccccc@{}}
    \toprule
    Cluster ($m_i,r$) & $\norm{x_\ell}_2$ & $\sum\norm{x_\ell}^2$ & $\sigma_{1:m_i}$ & $\sigma_{m_i+1}$ & $\tau_r$ & $\delta_W$ & Bright / worst \\
    \midrule
    24-step, $20$ ($1,2$)      & $[0.43,1.35]$   & $1.99999$  & $1.414$     & $1.6\!\cdot\!10^{-6}$ & $3.4\!\cdot\!10^{-6}$ & $1.2\!\cdot\!10^{-11}$ & $1.2\!\cdot\!10^{-6}$/$4.9\!\cdot\!10^{-6}$ \\
    24-step, $35$ ($1,2$)      & $[0.93,1.07]$   & $2.00000$  & $1.414$     & $2.9\!\cdot\!10^{-8}$ & $8.1\!\cdot\!10^{-7}$ & $6.6\!\cdot\!10^{-13}$ & $2.0\!\cdot\!10^{-8}$/$4.0\!\cdot\!10^{-8}$ \\
    24-step, $50$ ($1,3$)      & $[0.96,1.04]$   & $3.00000$  & $1.732$     & $5.5\!\cdot\!10^{-3}$ & $1.7\!\cdot\!10^{-6}$ & $4.5\!\cdot\!10^{-5}$  & $2.2\!\cdot\!10^{-3}$/$6.7\!\cdot\!10^{-3}$ \\
    24-step, $100$ ($1,4$)     & $[0.62,1.49]$   & $4.00000$  & $2.000$     & $7.3\!\cdot\!10^{-4}$ & $1.7\!\cdot\!10^{-7}$ & $7.2\!\cdot\!10^{-7}$  & $2.1\!\cdot\!10^{-4}$/$8.6\!\cdot\!10^{-4}$ \\
    \midrule
    Repeated, $100$ ($1,6$)    & $[0.24,1.59]$   & $6.00000$  & $2.449$     & $1.6\!\cdot\!10^{-7}$ & $3.0\!\cdot\!10^{-7}$ & $2.6\!\cdot\!10^{-13}$ & $5.0\!\cdot\!10^{-8}$/$3.4\!\cdot\!10^{-7}$ \\
    Repeated, $50$ ($2,5$)     & $[0.24,1.88]$   & $5.00001$  & $2.06,0.86$ & $3.5\!\cdot\!10^{-7}$ & $1.9\!\cdot\!10^{-6}$ & ---                    & $2.1\!\cdot\!10^{-7}$/$8.1\!\cdot\!10^{-7}$ \\
    \midrule
    Strako\v{s}, $55.5$ ($1,11$) & $[0.06,2.21]$  & $11.00000$ & $3.317$     & $1.9\!\cdot\!10^{-7}$ & $1.2\!\cdot\!10^{-6}$ & $1.8\!\cdot\!10^{-12}$ & $2.0\!\cdot\!10^{-8}$/$1.4\!\cdot\!10^{-6}$ \\
    Strako\v{s}, $100$ ($1,17$)  & $[0.005,3.55]$ & $17.00001$ & $4.123$     & $6.9\!\cdot\!10^{-6}$ & $2.9\!\cdot\!10^{-6}$ & $5.8\!\cdot\!10^{-11}$ & $4.2\!\cdot\!10^{-7}$/$3.3\!\cdot\!10^{-5}$ \\
    \bottomrule
  \end{tabular}
\end{table}

\paragraph{Sheet-shift intertwining and $r$-sheet quantization}
Diagonalizing a regularized numerical approximation to the endpoint completion $B_{\mathrm{opt}}=A_0+\Delta_{\mathrm{opt}}$ (at $(1+10^{-12})\alpha_{\mathrm{opt}}$) on the 24-step benchmark checks Remark~\ref{rem:ghost-birth} across $\lambda\in\{20,35,50,100\}$, where $\norm{(I-E_i^{(0)})E_i(B_{\mathrm{opt}})}_2$ lies in $[1.4\times 10^{-7},7.1\times 10^{-7}]$ and stays below $2\alpha_{\mathrm{opt}}/g_i$. Across~all three runs, \cref{eq:K-comm} holds to within $5.0\times 10^{-14}$ and every cluster obeys \cref{eq:K21-bound}; even during emergence of the third ghost at $\lambda_{12}=100$ ($j=16,r=2$, where $\norm{Y_C^T K_{16} Y_\perp}_2\approx 0.967$), the converged pair stays in sheets $1$--$2$ ($\norm{K_{21}}_F\approx 5.2\times 10^{-8}$, $\tau_2\approx 4.8\times 10^{-8}$, $\sum_{\ell=1}^2\norm{x_\ell}_2^2=2.0000001$, $\sigma_2(X_C)\approx 2.4\times 10^{-8}$). \Cref{fig:ghost-sheets}(a)--(b) and \cref{tab:ghost-sheets} confirm sequential unit-energy saturation on the simple-eigenvalue clusters and $10$- to $14$-order drops at $b=r+1$ (whereas the unbalanced $m_i=2,r=5$ cluster exhibits graded leading sheet energies dropping at $b=6$), with $\delta_W$ down to $2.6\times 10^{-13}$ and signed overlap $\ip{\psi_{\mathrm{unif}}}{\psi_{\mathrm{bright}}}>0.999992$ (exceeding $0.9999999999$ when $\sigma_2(X_C)<10^{-5}$).

\paragraph{Interference, bright SVD recovery, and multiplicity separation}
At 24-step $\lambda=20$ ($r=2$), $W_C=\bigl[\begin{smallmatrix}-0.8871 & -0.4615\\ -0.4615 & 0.8871\end{smallmatrix}\bigr]$ ($\delta_W\approx 1.2\times 10^{-11}$) produces constructive and destructive norms $\norm{x_1}_2\approx 1.3487$ and $\norm{x_2}_2\approx 0.4256$. On Strako\v{s} $k=128$, $\lambda_{16}=100$ ($r=17$, \cref{fig:ghost-sheets}(c)), $u_1$ reduces error $21\times$ relative to the near-dark ghost ($\norm{x_\ell}_2\approx 0.0050$, $\sin\approx 8.9\times 10^{-6}$) and $80\times$ relative to the worst ghost ($4.2\times 10^{-7}$ versus $3.3\times 10^{-5}$); on Repeated $\lambda=100$ ($5.0\times 10^{-8}$ versus best ghost $6.5\times 10^{-8}$) and Strako\v{s} $\lambda=55.5$ ($2.0\times 10^{-8}$ versus best $3.3\times 10^{-8}$, $70\times$ below worst $1.4\times 10^{-6}$), $u_1$ outperforms every individual ghost (\cref{fig:ghost-sheets}(d)), while the lifted right singular vector $\Psi_C w_1$ obeys $\sin\angle(w_1,c_C)\le\norm{\Delta X_C}_2^2/\sigma_1(X_C)^2$ on every simple cluster (Remark~\ref{rem:svd-role}). On~Repeated $k=40$ at exact multiplicity-$2$ $\lambda_{11}=50$ ($r=5$, unbalanced), $X_C$ has singular values $(2.0644, 0.8592, 3.5\times 10^{-7}, \dots)$: $\sigma_1^2+\sigma_2^2=5.00001$ recovers $r=5$ ($|\tr(R_C)|\approx 3.3\times 10^{-6}$) while its numerical rank identifies excited multiplicity $m_i=2$ ($\norm{(I-\Pi_{11})U_2}_2\approx 2.1\times 10^{-7}$).

\paragraph{Width-two block Lanczos ($p=2$), variable-width check, and balanced saturation}
We test the constant width-two specialization ($p_j\equiv 2$) of \cref{sec:block} using locally-orthogonal IEEE binary32 block Lanczos (local $\ran(V_j)^\perp$ projection, avoiding the coupling-conditioning symmetrization amplification of~\cite[Section~7.2, Proposition~6]{Sinha}, with no global reorthogonalization, seed $20261124$) on an exact repeated-eigenvalue block-Hadamard matrix ($s=12<N=20$, spectrum as in \cref{sec:exp-hard}\textup{(iv)} with $(50,50)$ preceding $(15,20,35)$) at $k=15$ ($M_k=30,m=16,\kappa_{\mathrm{opt}}=4$) and $k=22$ ($M_k=44,m=23,\kappa_{\mathrm{opt}}=\sqrt{23}\approx 4.80$). Both runs satisfy \cref{thm:block-lift} to machine precision ($\norm{U_+^T U_+-I}_2\le 4.0\times 10^{-15}$, \cref{eq:block-K-comm} residual~$\le 4.0\times 10^{-14}$) despite global orthogonality loss ($\norm{Q^T Q-I}_2=2.00$ and $3.00$). At $k=15<N$, $\alpha_{\mathrm{opt}}\approx 1.6\times 10^{-5}$ ($1.6\times 10^{-7}\norm{A}_2$, $6.6\%$ below $\norm{\Delta_0}_2$, $2.62\times$ above $\underline\alpha_{\mathrm{sv}}\approx 6.3\times 10^{-6}$ versus $3.33\times$ above $\underline\alpha_{\mathrm{Ritz}}$), and \cref{eq:block-pmin-lb} (60-digit arithmetic) gives $\norm{P_{\min}(Z_{32})\col(I_2,0)}_2\approx 1.1\times 10^{15}\ge\norm{B_{12}\cdots B_1}_2\approx 3.4\times 10^7$, certifying $\alpha\ge 7.0\times 10^{-7}$. At $k=22$ ($\alpha_{\mathrm{opt}}\approx 3.3\times 10^{-5}$, $1.5\%$ below $\norm{\Delta_0}_2$, $4.70\times$ above $\underline\alpha_{\mathrm{sv}}\approx 7.1\times 10^{-6}$ versus $6.81\times$ above $\underline\alpha_{\mathrm{Ritz}}$), the exact multiplicity-$2$ cluster at $\lambda_{11}=50$ ($m_i=2,r=6,q=3$) confirms \cref{thm:block-saturation}: ghost norms span $[0.074,1.29]$ with $\sum_{\ell=1}^6\norm{x_\ell}_2^2=6.00001$, $\sigma_{1:2}(X_C)=(1.732054,1.732049)\approx\sqrt{3}$ with $\sigma_3(X_C)\approx 3.5\times 10^{-7}$, sheet energies saturate at $2.0$ on sheets $1$--$3$ and drop $10.5$ orders to $5.6\times 10^{-11}$ at sheet $4$ ($\tau_3\approx 7.5\times 10^{-6}$, $\delta_W\approx 5.6\times 10^{-11}$), bright/dark subspace gaps are $4.8\times 10^{-6}$ and $7.1\times 10^{-6}$ (below $2.1\times 10^{-5}$ from \cref{eq:block-subspace-align}), and the bright SVD error $\norm{(I-\Pi_{11})U_2}_2\approx 1.5\times 10^{-7}$ is $16\times$ below the worst ghost sine ($2.3\times 10^{-6}$). A~prescribed exact-rational variable-width identity test at deflated widths $(3,2,1,1)$ ($k=s=3$) in the accompanying code checks isometry, sum recovery, shift and prefix commutators \cref{eq:block-K-comm}, and exact terminal block $B_3 B_2 B_1$.

\section{Conclusions and open problems}\label{sec:conclusions}
Embedding finite-precision Lanczos trajectories into a fixed multi-sheet Hilbert core $(\Hh_0,\Acal_0)$ restores exact backward-error analysis beyond loss of orthogonality and horizon $k\ge N$. Davis's symmetric completion attains the minimal perturbation norm $\alpha_{\mathrm{opt}}=\norm{E}_2$ for the specified stacked frame (and supports coupled continuous-spectrum realizations from prescribed tail densities whenever $\alpha_{\mathrm{opt}}>0$ and $\Kcal_0\not\subseteq S_{\mathrm{sat}}$), while model-independent Krylov singular-value and minimal-polynomial floors certify run-specific near-optimality relative to the unrestricted \cref{def:lifted-be} infimum $\alpha_*$. Simultaneously lifting entire ghost clusters explains repeated physical Ritz vectors through proximity to a subspace of rank at most $m_i$, bright/dark splitting, conditional unilateral sheet-shift saturation and squared-norm conservation under small localization and tail defects, and denominator-protected SVD extraction separating excited rank from angular accuracy across single-vector and variable-block recurrences.

Four theoretical questions remain open. First, an unrestricted \emph{a priori} $O(\alpha_{\mathrm{opt}}/\gamma_C)$ bound on the $q$-sheet tail $\tau_q=\norm{K_j^q Y_C}_F$ at $q=r/m_i$ fails without directional excitation: for $A=\diag(1,1,3,3,3)$, $k=j=3$, orthogonal adjacent blocks $V_1=V_3=[e_1,e_3]$, $V_2=V_4=[e_4,e_5]$, $T_{aa}=V_a^T A V_a$, and $B_a=hI_2$ ($0<h<1/4$), one has $\alpha_{\mathrm{opt}}=h(1+\sqrt{5})/2$, $r=m_i=2$, $q=1$, and $\gamma_C\to 2$, yet the antisymmetric unit Ritz vector supported on the first coordinates of blocks $1$ and $3$ has zero physical image and shifted norm $1/\sqrt{2}$, forcing $\tau_1\ge 1/\sqrt{2}$ as $\alpha_{\mathrm{opt}}/\gamma_C\to 0$; while companion work establishes a residual-independent Gram-trace bound on $|\tr(R_C)|$ for contiguous separated scalar-tridiagonal clusters of arbitrary multiplicity and a residual-dependent scalar bound on $\tau_r$, identifying residual-independent and directional-excitation conditions yielding \emph{a priori} control of $\tau_q$ at $q=r/m_i$ remains open. Second, explaining the mild observed fixed-$N$ horizon growth ($\alpha_{\mathrm{opt}}/(u\norm{A}_2)\approx 2.84, 8.08, 12.13, 17.94$ at $k=16,32,64,128$ on Strako\v{s} $N=16$) beyond deterministic expected-sheet-depth Stein bounds would bridge empirical behavior and worst-case $\mathrm{poly}(k,N)$ estimates. Third,~\cref{thm:minimal-Q} is optimal for the fixed stacked frame $\Phi_{\mathrm{opt}}$: relaxing $\Scal\Phi_+=\Phi_+ K$ while holding both $\phi_1$ and $D_{\mathrm{opt}}$ fixed can already strictly beat $\alpha_{\mathrm{opt}}$ (for $A=\left[\begin{smallmatrix}0&1&1\\1&0&0\\1&0&0\end{smallmatrix}\right]$, $q_1=e_1$, $q_2=e_2$, $\alpha_1=0$, $\beta_1=1$ on two sheets, setting $w=(e_2+e_3)/\sqrt{2}$ and $\phi_2=\tfrac{1}{2}(e_2+w,e_2-w)$ cuts $\alpha$ from $1$ to $\sqrt{2-\sqrt{2}}\approx 0.765$), whereas also varying the hidden component of $\phi_1$ at fixed $D_{\mathrm{opt}}$ cuts $\alpha$ from $1$ to $((5-\sqrt{5})/4)^{1/2}\approx 0.831$ for the $N=2$ example of \cref{cor:cont-spec}\textup{(ii)} and to $0$ on the \cref{sec:constructive} example; closed-form, spectrum-free, or block tighter lifts (beyond finite semidefinite characterizations) and sharper multi-gap or $Q$-coupled lower bounds remain open. Fourth, $D\Acal_0=AD$ splits $f(A)q_1-Q_k f(T_k)e_1$ into $D(f(\Acal_0)-f(\Acal))\phi_1$ plus $D(f(\Acal)\phi_1-\Phi_k f(T_k)e_1)$, inviting lifted matrix-function analysis.
	
\appendix
\section{Technical lemma and deferred proofs}\label{app:proofs}
\begin{lemma}[Finite lift and norm-minimal symmetric completion]\label{lem:finite-known}
The triangular Gram identity is Paige~\textup{\cite[Theorem~2.1]{Paige2009}}; the stacked lift is Chen~\textup{\cite[eq.~(5.6) and Lemma~5.3]{Chen2026}}; the completion applies Davis~\textup{\cite[pp.~3 and 6]{Davis1984}}. For every nonterminated $k$-step run, $U_+$ in \cref{eq:U-E} satisfies $U_+^T U_+=I_m$, $D_{\mathrm{sum}}U_+=Q$, $U_+ e_1=\col(q_1,0,\dots,0)$, and symmetric $G:=U^T E\in\R^{k\times k}$. The minimum spectral norm over symmetric $\Delta'\in\R^{Nm\times Nm}$ with $\Delta' U=-E$ equals $\norm{E}$. Writing $E_\perp:=(I-UU^T)E$, $M_0:=(\norm{E}^2 I_k-G^2)^{1/2}$, and $N_0:=E_\perp M_0^\dagger$ (Moore--Penrose pseudo-inverse $^\dagger$), this minimum is attained by the rank-at-most-$2k$ perturbation ($\Delta_{\mathrm{opt}}:=0$ if $E=0$)
\begin{equation}\label{eq:Delta-opt}
  \Delta_{\mathrm{opt}} = -UGU^T - E_\perp U^T - UE_\perp^T + N_0 G N_0^T, \qquad \norm{\Delta_{\mathrm{opt}}} = \norm{E}.
\end{equation}
Hence $B_{\mathrm{opt}}:=A_0+\Delta_{\mathrm{opt}}$ is symmetric, executes exact Lanczos with basis $U_+$ and $(\alpha_j,\beta_j)_{j=1}^k$ from $U_+ e_1$, and pairs its eigenvalues within $\norm{E}$ of $A_0$.
\end{lemma}
\begin{proof}
From $Q^T Q=(I_m+R)+(I_m+R)^T-I_m$, $\Gamma=(I_m+R)^{-1}$, and $K=I_m-\Gamma$, we get $\Gamma^T Q^T Q\Gamma=I_m-K^T K$ ($\norm{K}\le 1$) and telescoping $\sum_{b=0}^{m-1}(K^b)^T(I_m-K^T K)K^b=I_m-(K^m)^T K^m=I_m$ (as $K=R\Gamma$ is strictly upper triangular, $K^m=0$), proving $U_+^T U_+=I_m$. Likewise $D_{\mathrm{sum}}U_+=Q\Gamma(I_m-K)^{-1}=Q$, $U_+ e_1=\col(q_1,0,\dots,0)$ (as $\Gamma e_1=e_1,Ke_1=0$), and $G=U^T A_0 U-T_k=G^T$. When~$E\ne 0$, $E^T E=G^2+E_\perp^T E_\perp\preceq\norm{E}^2 I_k$ implies $E_\perp^T E_\perp\preceq M_0^2$, so $N_0 M_0=E_\perp$ and $\norm{N_0}\le 1$. Since $U^T N_0=0$, $L:=[U\ N_0]$ is a contraction, and as $G,M_0$ commute,
\[
  \Delta_{\mathrm{opt}} = -L\begin{bmatrix} G & M_0 \\ M_0 & -G \end{bmatrix}L^T,
  \qquad
  \begin{bmatrix} G & M_0 \\ M_0 & -G \end{bmatrix}^{\!2} = \norm{E}^2 I_{2k},
\]
so $\Delta_{\mathrm{opt}}$ is symmetric of rank at most $2k$, obeys $\Delta_{\mathrm{opt}}U=-UG-N_0 M_0=-E$ and $\norm{\Delta_{\mathrm{opt}}}\le\norm{E}$ (while $\norm{\Delta'}\ge\norm{\Delta' U}=\norm{E}$ for any symmetric $\Delta'$ with $\Delta' U=-E$), and Weyl's eigenvalue perturbation theorem pairs the sorted eigenvalues of $B_{\mathrm{opt}}$ within $\norm{E}$ of the $m$-fold spectrum of $A$.
\end{proof}

\begin{proof}[Proof of \cref{lem:core-id}]
Summing $\lambda_i DE_i^{(0)}=\lambda_i\Pi_i D$ gives $D\Acal_0=AD$; conversely, $D\Acal_0=AD$ implies $Dp_i(\Acal_0)=p_i(A)D$ for the Lagrange interpolant $p_i(\lambda_\ell)=\delta_{i\ell}$, yielding $DE_i^{(0)}=\Pi_i D$. Left-multiplying $(\Acal_0+\alpha\Bcal)\Phi_k=\Phi_+\Tb$ by $D$ gives \cref{eq:exact-res-id}; isometry of $\Phi_+$ yields $\norm{D}\ge\norm{Q}_2\ge 1$, and self-adjoint spectral perturbation \cite[Problem~3.6, p.~98]{Teschl2009} yields $\spec(\Acal)\subseteq\Lambda_\alpha$.
\end{proof}

\begin{proof}[Proof of \cref{thm:minimal-Q}]
By \cref{lem:finite-known}, zero-padding preserves $\norm{\alpha_{\mathrm{opt}}\Bcal_{\mathrm{opt}}}=\alpha_{\mathrm{opt}}$ ($\Bcal_{\mathrm{opt}}=0$ if $\alpha_{\mathrm{opt}}=0$), $\rank(\alpha_{\mathrm{opt}}\Bcal_{\mathrm{opt}})\le 2k$, $\Phi_{\mathrm{opt}}^*\Phi_{\mathrm{opt}}=I_m$, $\Acal_{\mathrm{opt}}\Phi_k=\Phi_{\mathrm{opt}}\Tb$, $D_{\mathrm{opt}}\Phi_{\mathrm{opt}}=D_{\mathrm{sum}}U_+=Q$, and $\Phi_{\mathrm{opt}}e_1=\col(q_1,0,\dots)$. Each sheet of $J_{\mathrm{opt}}$ scales $I_N$, giving $D_{\mathrm{opt}}E_i^{(0)}=\Pi_i D_{\mathrm{opt}}$ and $\spec(\Acal_{\mathrm{opt}})\subseteq\Lambda_{\alpha_{\mathrm{opt}}}$ (\cref{lem:core-id}); any self-adjoint $\Delta'$ with $(\Acal_0+\Delta')\Phi_k=\Phi_{\mathrm{opt}}\Tb$ obeys $\Delta'\Phi_k=-\col(E,0,\dots)$, so $\norm{\Delta'}\ge\norm{E}_2$.
\end{proof}

\begin{proof}[Proof of \cref{cor:cont-spec}]
(i)~Via the discrete sine transform onto $L^2((0,\pi),\frac{2}{\pi}\,d\vartheta)$, $\mathcal{T}_{\mathrm{tail}}=\tfrac{1}{2}(\Scal_{\mathrm{tail}}+\Scal_{\mathrm{tail}}^*)$ is unitarily equivalent to multiplication by $\cos\vartheta$ with $\norm{\mathcal{T}_{\mathrm{tail}}}=1$ and $\spec=\spec_{\mathrm{ac}}=[-1,1]$, so $\Acal_{\mathrm{cont}}=B_{\mathrm{opt}}\oplus(I_{\mathrm{tail}}\otimes A+\alpha_{\mathrm{opt}}\mathcal{T}_{\mathrm{tail}}\otimes I_N)$ is admissible with $\norm{\Bcal_{\mathrm{cont}}}=1$, $\spec(\Acal_{\mathrm{cont}})=\spec_{\mathrm{ess}}(\Acal_{\mathrm{cont}})=\Lambda_{\alpha_{\mathrm{opt}}}$, and $\phi_1\in\Hh_{\mathrm{pp}}(\Acal_{\mathrm{cont}})$.

(ii)~For necessity, let $\Delta=\left[\begin{smallmatrix}-G & -E_\perp^*\\ -E_\perp & Z\end{smallmatrix}\right]$ on $\Hh_k\oplus\Hh_k^\perp$ ($\Hh_k^\perp=\Hh_{\mathrm{rem}}\oplus\Hh_{\mathrm{tail}}$) be self-adjoint with $\Delta\Phi_k=-\col(E,0,\dots)$ and $\norm{\Delta}\le\alpha_{\mathrm{opt}}$. For $\sigma\in\{\pm 1\}$ and $z\in\Hh_k^\perp$, $\ker(\alpha_{\mathrm{opt}}I_k+\sigma G)\subseteq\ker(M_0)$ implies $x:=-\sigma(\alpha_{\mathrm{opt}}I_k+\sigma G)^\dagger M_0 N_0^* z$ obeys $(\alpha_{\mathrm{opt}}I_k+\sigma G)x=-\sigma E_\perp^* z$. Then $\ip{\Phi_k x+z}{(\alpha_{\mathrm{opt}}I-\sigma\Delta)(\Phi_k x+z)}\ge 0$ and $N_0 M_0(\alpha_{\mathrm{opt}}I_k+\sigma G)^\dagger M_0 N_0^*=N_0(\alpha_{\mathrm{opt}}I_k-\sigma G)N_0^*$ (as $N_0|_{\ker M_0}=0$) yield
\[
  -\alpha_{\mathrm{opt}}(I_{\Hh_k^\perp}-N_0 N_0^*) \preceq Z - N_0 G N_0^* \preceq \alpha_{\mathrm{opt}}(I_{\Hh_k^\perp}-N_0 N_0^*).
\]
Hence $(Z-N_0 G N_0^*)v=0$ for every $v\in\ker(\Omega_0)$, so $\Delta|_{S_{\mathrm{sat}}}=\Delta_{\mathrm{opt}}|_{S_{\mathrm{sat}}}$. If $\Kcal_0\subseteq S_{\mathrm{sat}}$, induction gives $(\Acal_0+\Delta)^\ell\phi_1=B_{\mathrm{opt}}^\ell\phi_1\in\Kcal_0$ for all $\ell\ge 0$, so $\phi_1$ lies in the finite-dimensional invariant subspace $\Kcal_0\subseteq\Hh_{\mathrm{pp}}(\Acal_0+\Delta)$. For $A=\diag(0,1)$, $Q=I_2$, $T_1=[0]$, $\beta_1=1$, one has $E=-\phi_2$, $\alpha_{\mathrm{opt}}=1$, $N_0=-\phi_2$, $\ker(\Omega_0)=\mathrm{span}\{\phi_2\}$, and $B_{\mathrm{opt}}\phi_2=\phi_1+\phi_2\in S_{\mathrm{sat}}$, confirming sharpness.

For sufficiency ($\Kcal_0\not\subseteq S_{\mathrm{sat}}$), let $d\ge k$ be minimal with $v_d:=B_{\mathrm{opt}}^d\phi_1\notin S_{\mathrm{sat}}$; then $w_d:=P_{\Hh_{\mathrm{rem}}}v_d\notin\ker(\Omega_0)$, $\chi:=\Omega_0 w_d\ne 0$, and $\nu_d:=\ip{v_d}{\chi}=\norm{\Omega_0^{1/2}w_d}_2^2>0$. \mbox{With}~$L:=[U\ N_0]$ and $W:=\alpha_{\mathrm{opt}}^{-1}\left[\begin{smallmatrix}G & M_0\\ M_0 & -G\end{smallmatrix}\right]$ ($W^2=I_{2k}$, $L L^T=U U^T+N_0 N_0^T$),
\[
  \alpha_{\mathrm{opt}}I_{\Hh_{\mathrm{fin}}} - \sigma\Delta_{\mathrm{opt}} = \alpha_{\mathrm{opt}}(I_{\Hh_{\mathrm{fin}}}-LL^T) + \alpha_{\mathrm{opt}}L(I_{2k}+\sigma W)L^T \succeq 0_{\Hh_k}\oplus\alpha_{\mathrm{opt}}\Omega_0.
\]
With $\mathcal{J}_{\mathrm{tail}}:=\sum_{i=1}^s(\alpha_{\mathrm{tail}}\mathcal{J}_i\otimes\Pi_i)$, $\Acal_{\mathrm{tail}}:=(I_{\mathrm{tail}}\otimes A)+\mathcal{J}_{\mathrm{tail}}$, and $z=\Phi_k x+z_1+z_2$ ($z_1\in\Hh_{\mathrm{rem}}$, $z_2\in\Hh_{\mathrm{tail}}$), $|\ip{\chi}{z_1}|\le\sqrt{\nu_d}\norm{\Omega_0^{1/2}z_1}_2$ and $\norm{h_{\mathrm{coup}}}_2=1$ give $\alpha_{\mathrm{opt}}(I-\sigma\Bcal_{\mathrm{coup}})\succeq 0$ for $\alpha_{\mathrm{tail}}\in(0,\alpha_{\mathrm{opt}})$ and $\omega\le\sqrt{\alpha_{\mathrm{opt}}(\alpha_{\mathrm{opt}}-\alpha_{\mathrm{tail}})/\nu_d}$. At~$\alpha_{\mathrm{tail}}=\alpha_{\mathrm{opt}}$ with $C_{\mu_i}<\infty$, Cauchy--Schwarz in $L^2([-1,1],d\mu_i)$ bounds $|\ip{h_{\mathrm{coup}}}{z_2}|^2$ by $\bigl(\sum_i\xi_i^2 C_{\mu_i}\bigr)\ip{z_2}{(I-\sigma\sum_i\mathcal{J}_i\otimes\Pi_i)z_2}$, giving $\norm{\Bcal_{\mathrm{coup}}}=1$ under the stated $\omega$ bound. Since $\chi,h_{\mathrm{coup}}\perp\Hh_k$, admissibility holds; since $\Acal_{\mathrm{coup}}-(B_{\mathrm{opt}}\oplus\Acal_{\mathrm{tail}})$ has rank~$2$ and $\dim\Hh_{\mathrm{fin}}<\infty$, Weyl's theorem and atom-free $\mu_i$ equate $\spec_{\mathrm{ess}}(\Acal_{\mathrm{coup}})$ to $\spec_{\mathrm{ess}}(\Acal_{\mathrm{tail}})$, equal to $\bigcup_{i=1}^s(\lambda_i+\alpha_{\mathrm{tail}}\mathrm{supp}(\mu_i))$ ($\spec=\spec_{\mathrm{ess}}=\Lambda_{\alpha_{\mathrm{opt}}}$ if $\mathrm{supp}(\mu_i)=[-1,1]$ at full width).

Finally, for $z\in\mathbb{C}^+$ set $R_0(z):=(B_{\mathrm{opt}}-zI)^{-1}$, $\varphi_1(z):=\ip{\phi_1}{R_0(z)\chi}$, $\varphi_2(z):=\ip{\chi}{R_0(z)\chi}$, and $\mathcal{M}_{\mathrm{tail}}(z):=\ip{h_{\mathrm{coup}}}{(\Acal_{\mathrm{tail}}-zI)^{-1}h_{\mathrm{coup}}}$, which equals $\sum_{i=1}^s\xi_i^2\int(t-z)^{-1}\,d\tilde\mu_i(t)$, where $\tilde\mu_i$ pushes $\mu_i$ forward to $[\lambda_i-\alpha_{\mathrm{tail}},\lambda_i+\alpha_{\mathrm{tail}}]$. By~the Schur-complement resolvent and Sherman--Morrison formulas on $\Hh_{\mathrm{fin}}\oplus\Hh_{\mathrm{tail}}$,
\[
  \ip{\phi_1}{(\Acal_{\mathrm{coup}}-zI)^{-1}\phi_1} = \ip{\phi_1}{R_0(z)\phi_1} + \frac{\omega^2\varphi_1(z)^2\,\mathcal{M}_{\mathrm{tail}}(z)}{1 - \omega^2\varphi_2(z)\,\mathcal{M}_{\mathrm{tail}}(z)}.
\]
Because $v_\ell=B_{\mathrm{opt}}^\ell\phi_1\in S_{\mathrm{sat}}$ for $0\le\ell<d$ obeys $\ip{v_\ell}{\chi}=0$ while $\ip{v_d}{\chi}=\nu_d>0$, the Neumann series yields $\lim_{|z|\to\infty} z^{d+1}\varphi_1(z)=-\nu_d\ne 0$, so the real rational function $\varphi_1(\lambda)$ is not identically zero and has at most $Nm-1$ zeros. Off~$\spec(B_{\mathrm{opt}})$, taking $\frac{1}{\pi}\Im(\cdot)$ as $z\to\lambda+i0^+$ yields the transformed AC spectral density of $\phi_1$:
\[
  \frac{d\nu_{\phi_1}^{\mathrm{ac}}}{d\lambda}(\lambda) = \frac{\omega^2\varphi_1(\lambda)^2\,\tilde w(\lambda)}{\bigl(1-\omega^2\varphi_2(\lambda)\Re\mathcal{M}_{\mathrm{tail}}(\lambda+i0^+)\bigr)^2 + \bigl(\pi\omega^2\varphi_2(\lambda)\tilde w(\lambda)\bigr)^2} > 0
\]
a.e.\ where $\tilde w(\lambda)>0$, so $\phi_1\notin\Hh_{\mathrm{pp}}(\Acal_{\mathrm{coup}})$ and exact Lanczos never terminates. For $\Kcal_0\subseteq S_{\mathrm{sat}}$ and $\alpha>\alpha_{\mathrm{opt}}$, $N_\alpha^*N_\alpha\preceq M_\alpha^{-1}(\alpha_{\mathrm{opt}}^2 I_k-G^2)M_\alpha^{-1}\preceq(\alpha_{\mathrm{opt}}^2/\alpha^2)I_k$ (since $(\alpha_{\mathrm{opt}}^2-g^2)/(\alpha^2-g^2)\le\alpha_{\mathrm{opt}}^2/\alpha^2$ for $|g|\le\alpha_{\mathrm{opt}}$), giving $\norm{\Delta_\alpha}\le\alpha$ and $\Omega_\alpha:=I_{\Hh_{\mathrm{rem}}}-N_\alpha N_\alpha^*\succeq c_\alpha I$ ($c_\alpha=1-\alpha_{\mathrm{opt}}^2/\alpha^2>0$). Taking $\chi=\phi_m$ ($\norm{\phi_m}_2=1$, $\phi_m\perp\Hh_k$, $d=k$) with $\alpha I_{\Hh_{\mathrm{fin}}}-\sigma\Delta_\alpha\succeq 0_{\Hh_k}\oplus\alpha c_\alpha I_{\Hh_{\mathrm{rem}}}$ yields $\norm{\alpha\Bcal_{\mathrm{coup}}}\le\alpha$ under the stated $\omega$ bounds, and the same resolvent formula succeeds.
\end{proof}

\begin{proof}[Proof of \cref{thm:minpoly-lb}]
Since $k\ge s$, forming $P_{\min}(Z_m)e_1$ uses only the first $s\le k$ columns of $Z_m$ (equal to $\Tb$), so $P_{\min}(\Acal)\phi_1=\Phi_+ P_{\min}(Z_m)e_1$ has norm $\norm{P_{\min}(Z_m)e_1}_2\le\max_{t\in\Lambda_\alpha}|P_{\min}(t)|$ \cite[Theorem~3.1]{Teschl2009}. Monicity of $P_{\min}$ makes entry $s+1$ equal to $\beta_1\cdots\beta_s>0$, and bounding $|t-\lambda_i|\le\alpha$, $|t-\lambda_\ell|\le|\lambda_\ell-\lambda_i|+\alpha$ on $[\lambda_i-\alpha,\lambda_i+\alpha]$ yields \cref{eq:alpha-pa-lb}.
\end{proof}

\begin{proof}[Proof of \cref{lem:lifted-trapping}]
Each unit $\psi_\ell=\Phi_j y_\ell$ obeys $\theta_\ell=\ip{\psi_\ell}{\Acal\psi_\ell}\in[\lambda_1-\alpha,\lambda_s+\alpha]$ (\cref{lem:core-id}) and $(\Acal-\theta_\ell I)\psi_\ell=(\zeta_C)_\ell\phi_{j+1}$, giving \cref{eq:scalarcert}. \mbox{Applying}~$Y_C$ on the right of $(\Acal_0+\alpha\Bcal)\Phi_j=\Phi_j T_j+\beta_j\phi_{j+1}e_j^T$ equates $(\Acal_0-\lambda_i I)\Psi_C$ to $\Psi_C(\Theta_C-\lambda_i I_r)+\phi_{j+1}\zeta_C^T$ minus $\alpha\Bcal\Psi_C$; using $\Psi_C^*\phi_{j+1}=0$, projecting and inverting $(\Acal_0-\lambda_i I)|_{\ran(I-E_i^{(0)})}$ (norm $1/g_i$) gives \cref{eq:lifted-trapping}. \mbox{Likewise,}~writing $(\Acal_0-\theta_\ell I)\psi_\ell$ as $(\zeta_C)_\ell\phi_{j+1}-\alpha\Bcal\psi_\ell$ bounds $\gamma_i(C)^2\norm{(I-E_i^{(0)})\psi_\ell}_2^2$ by $\norm{(I-E_i^{(0)})(\Acal_0-\theta_\ell I)\psi_\ell}_2^2$, summing to \cref{eq:lifted-trapping-F}.
\end{proof}

\begin{proof}[Proof of \cref{thm:rank-collapse}]
Core alignment $DE_i^{(0)}=\Pi_i D$ yields \cref{eq:Xc-split}, and \cref{lem:lifted-trapping} gives $\norm{\Delta X_C}_2\le\norm{D}\eta_C$ and $\norm{\Delta X_C}_F\le\norm{D}\eta_{C,F}$; projecting the relation $(A-\theta_\ell I)x_\ell=(\zeta_C)_\ell q_{j+1}+{F(:,1:j)}y_\ell$ by $I-\Pi_i$ and summing gives the second branch of \cref{eq:DeltaXc-F}. Since $\rank(X_C^{\mathrm{core}})\le m_i$, Weyl yields $\sigma_{m_i+1}(X_C)\le\norm{\Delta X_C}_2$.
\end{proof}

\begin{proof}[Proof of \cref{thm:sheet-shift} and \cref{cor:off-cluster}]
Sheet-wise invariance gives $\Scal\Acal_0=\Acal_0\Scal$ and $\Scal E_i^{(0)}=E_i^{(0)}\Scal$. Strict upper triangularity of $K$ ($K^m=0$) gives $\Scal\Phi_{\mathrm{opt}}=\Phi_{\mathrm{opt}}K$ and \cref{eq:shift-exact}. Applying $\Scal$ to $\Acal_0\Phi_j=\Phi_j T_j+\beta_j\phi_{j+1}e_j^T+E_j^{\mathrm{pad}}$, substituting $\Acal_0\Phi_j$ on the left of $\Acal_0\Phi_j K_j$, and left-multiplying by $\Phi_j^*$ ($\Phi_j^*\Phi_j=I_j$, $\Phi_j^*\phi_{j+1}=0$) gives \cref{eq:K-comm} with norm at most $2\norm{E(:,1:j)}_2\le 2\alpha_{\mathrm{opt}}$. Iterating \cref{eq:shift-exact} gives $\norm{\Scal^b\Psi_C}_F=\norm{K_j^b Y_C}_F$. For $1\le r<j$, multiplying \cref{eq:K-comm} by $Y_\perp^T$ and $Y_C$ gives $K_{21}\Theta_C-\Theta_\perp K_{21}=Y_\perp^T\Phi_j^*(E_j^{\mathrm{pad}}K_j-\Scal E_j^{\mathrm{pad}})Y_C-(Y_\perp^T k_{j+1})\zeta_C^T$; entrywise division by $|\theta_\ell-\theta'_{\ell'}|\ge\gamma_C$ yields \cref{eq:K21-bound}.
\end{proof}

\begin{proof}[Proof of \cref{thm:sheet-saturation}]
With isometry $P_{1:r,i}:=[e_1\otimes v_i,\dots,e_r\otimes v_i]:\R^r\to\Hh_0$, $W_C=P_{1:r,i}^*\Psi_C$ satisfies $W_C^T W_C\preceq I_r$ and $W_C W_C^T\preceq I_r$. Splitting $\norm{\Psi_C}_F^2=r$ across $\ran P_{1:r,i}$, sheets $b>r$ in $\ran E_i^{(0)}$, and $(I-E_i^{(0)})\Psi_C$ yields
\[
  \tr(I_r - W_C^T W_C) = \tr(I_r - W_C W_C^T) = \sum_{b=r+1}^m \norm{v_i^T\Psi_C^{(b)}}_2^2 + \eps_C^2 \le \tau_r^2 + \eps_C^2 = \delta_{\mathrm{sheet}},
\]
giving \cref{eq:WC-orth} since $0\preceq S\preceq\tr(S)I_r$; adding $\norm{(I-\Pi_i)\Psi_C^{(b)}}_F^2\le\eps_C^2$ yields the sheet-energy bounds. Finally, $c_C^T=v_i^T D_{\mathrm{opt}}\Psi_C$ equals $\mathbf{1}_r^T W_C+t_C^T$, where $t_C^T:=\sum_{b=r+1}^m v_i^T\Psi_C^{(b)}$ obeys $\norm{t_C}_2\le\sqrt{m-r}\,\tau_r$ by Cauchy--Schwarz.
\end{proof}

\begin{proof}[Proof of \cref{thm:bright-dark-sheets}]
Writing $\psi_{\mathrm{unif}}=P_{1:r,i}(\mathbf{1}_r/\sqrt{r})$ and $\mathbf{1}_r^T W_C=c_C^T-t_C^T$, \cref{eq:sheet-interference,eq:energy-cons} yield
\[
  \ip{\psi_{\mathrm{unif}}}{\psi_{\mathrm{bright}}}
  = \frac{\norm{c_C}_2^2 - t_C^T c_C}{\sqrt{r}\,\norm{c_C}_2}
  \ge \frac{\norm{c_C}_2 - \norm{t_C}_2}{\sqrt{r}}
  \ge 1 - \delta_{\mathrm{sheet}} - 2\sqrt{\frac{m-r}{r}}\,\tau_r.
\]
Writing $I-\Pi_{\Zcal_r}=(I-P_{1:r,i}P_{1:r,i}^*)+\psi_{\mathrm{unif}}\psi_{\mathrm{unif}}^*$ orthogonally, any unit $\psi=\Psi_C w\in\Lcal_{\mathrm{dark}}$ ($c_C^T w=0$) obeys $\norm{(I-P_{1:r,i}P_{1:r,i}^*)\psi}_2^2=w^T(I_r-W_C^T W_C)w$, which is at most $\delta_{\mathrm{sheet}}$, together with $|\ip{\psi_{\mathrm{unif}}}{\psi}|=r^{-1/2}|t_C^T w|\le\sqrt{(m-r)/r}\,\tau_r$; summing squares proves $\norm{(I-\Pi_{\Zcal_r})\psi}_2^2\le\eps_C^2+(m/r)\tau_r^2$.
\end{proof}

\begin{proof}[Proof of \cref{thm:block-lift}]
(i)~Since $V_j^T V_j=I_{p_j}$, $Q^T Q=I_M+R+R^T$ with $R$ strictly block upper triangular ($m\times m$ blocks), so $R^m=0$, $\Gamma=(I_M+R)^{-1}$ has identity diagonal blocks, and $K=I_M-\Gamma=R\Gamma$ obeys $K^m=0$. \Cref{lem:finite-known} gives $U_+^T U_+=I_M$, $D_{\mathrm{sum}}U_+=Q$, $\Phi_{\mathrm{opt},[1]}=\col(V_1,0,\dots)$, symmetric $G=U^T A_0 U-T_k$, and Davis completion $\Delta_{\mathrm{opt}}$ with $\norm{\Delta_{\mathrm{opt}}}_2=\alpha_{\mathrm{opt}}$, $\rank(\Delta_{\mathrm{opt}})\le 2M_k$, and $\kappa_{\mathrm{opt}}=\sqrt{m}$. For \cref{cor:cont-spec}, $\Kcal_0\not\subseteq S_{\mathrm{sat}}$ gives some unit $u_1\in\ran(\Phi_{\mathrm{opt},[1]})$ whose orbit leaves $S_{\mathrm{sat}}$ (if unit $\phi_{\mathrm{end}}\in\ran(\Phi_{\mathrm{opt},[m]})$ obeys $\norm{N_0^*\phi_{\mathrm{end}}}_2<1$, multiplying $B_{\mathrm{opt}}\Phi_{[j]}=\Phi_{[j-1]}B_{j-1}^T+\Phi_{[j]}T_{j,j}+\Phi_{[j+1]}B_j$ on the right by $B_j^\dagger$ yields $\ran(\Phi_{\mathrm{opt},[m]})\subseteq\Kcal_0$, so $\Kcal_0\not\subseteq S_{\mathrm{sat}}$); applying the scalar resolvent proof to $u_1$ gives $u_1\notin\Hh_{\mathrm{pp}}(\Acal_{\mathrm{coup}})$, so block Lanczos never terminates.

(ii)~Repeating the proof of \cref{thm:necessary-alpha} on $\Phi_k:\R^{M_k}\to\Hh_0$ with $\Acal\Phi_k=\Phi_+\Tb$ yields $\alpha\ge\underline\alpha_{\mathrm{sv}}$; for any $1\le j\le k$ and unit Ritz pair $T_j y=\theta y$, $\psi:=\Phi_j y$ obeys $(\Acal-\theta I)\psi=\Phi_{[j+1]}B_j\iota_j^T y$ of norm $\norm{B_j\iota_j^T y}_2$, giving $\underline\alpha_{\mathrm{sv}}\ge\underline\alpha_{\mathrm{Ritz}}$ and \cref{eq:block-ritz-lb}. For $k\ge s$, $P_{\min}(Z_M)\col(I_{p_1},0)$ uses only the first $M_s\le M_k$ columns of $Z_M$ (equal to ${\Tb(:,1:M_s)}$), so $P_{\min}(\Acal)\Phi_{[1]}=\Phi_+ P_{\min}(Z_M)\col(I_{p_1},0)$ obeys $\norm{P_{\min}(Z_M)\col(I_{p_1},0)}_2\le\max_{t\in\Lambda_\alpha}|P_{\min}(t)|$; its $(s+1)$st block row equals the surjective (hence nonzero) product $B_s\cdots B_1$, proving \cref{eq:block-pmin-lb}.

(iii)~Isometry of $\Phi_+$ ($\Phi_j^*\Phi_{[j+1]}=0$) and $V_{j+1}$ gives $\norm{\Phi_{[j+1]}Z_C}_2=\norm{Z_C}_2$, while $\norm{\Phi_{[j+1]}Z_C}_F$ and $\norm{V_{j+1}Z_C}_F$ both equal $\norm{Z_C}_F$, transferring \cref{lem:lifted-trapping,thm:rank-collapse,thm:bright-dark,cor:svd-extract} verbatim; strict block upper triangularity of $K$ yields $\Scal\Phi_j=\Phi_j K_j$, $\Scal\Phi_{[j+1]}=\Phi_j K_{[j+1]}$, \cref{eq:block-K-comm}, and \cref{eq:K21-bound} with $\norm{Z_C}_F$.
\end{proof}

\begin{proof}[Proof of \cref{thm:block-saturation}]
(i)~Fixing an orthonormal basis $O_i\in\R^{N\times m_i}$ of $\Vcal_i$ ($\Pi_i=O_i O_i^T$) so $P_{q,i}$ stacks $e_b\otimes O_i$ ($1\le b\le q$, $P_{q,i}P_{q,i}^*=\Pi_{q,i}$; another choice only left-multiplies $W_C$ orthogonally), $W_C^T W_C\preceq I_r$, $W_C W_C^T\preceq I_r$, and splitting $I-\Pi_{q,i}=(I-E_i^{(0)})+E_i^{(0)}(I-\Pi_{q,i})$ gives
\[
  \tr(I_r - W_C^T W_C) = \tr(I_r - W_C W_C^T) = \eps_C^2 + \sum_{b=q+1}^m \norm{\Pi_i\Psi_C^{(b)}}_F^2 \le \delta_{\mathrm{sheet},q}.
\]
Thus $0\preceq I_r-W_C^T W_C\preceq\delta_{\mathrm{sheet},q}I_r$ and $0\preceq I_r-W_C W_C^T\preceq\delta_{\mathrm{sheet},q}I_r$. Each $m_i\times m_i$ diagonal block $b$ of $I_r-W_C W_C^T$ is positive semi-definite with trace $m_i-\norm{\Pi_i\Psi_C^{(b)}}_F^2\le\delta_{\mathrm{sheet},q}$; adding $\norm{(I-\Pi_i)\Psi_C^{(b)}}_F^2\le\eps_C^2$ gives the sheet-energy bounds.

(ii)~Split $X_C^{\mathrm{core}}=\Pi_i D_{\mathrm{opt}}\Psi_C$ as $C_{\mathrm{lead}}+C_{\mathrm{tail}}$, where $C_{\mathrm{lead}}:=\sum_{b=1}^q\Pi_i\Psi_C^{(b)}$ equals both $O_i(\mathbf{1}_q^T\otimes I_{m_i})W_C$ and $\sqrt{q}\,(\bar{e}_q^*\otimes\Pi_i)\Psi_C$, and $C_{\mathrm{tail}}:=\sum_{b=q+1}^m\Pi_i\Psi_C^{(b)}$ obeys $\norm{C_{\mathrm{tail}}}_2\le\norm{C_{\mathrm{tail}}}_F\le\sqrt{m-q}\,\tau_q$ by Cauchy--Schwarz. By part~(i), $O_i^T C_{\mathrm{lead}}C_{\mathrm{lead}}^T O_i$ lies between $q(1-\delta_{\mathrm{sheet},q})I_{m_i}$ and $qI_{m_i}$, so for $\delta_{\mathrm{sheet},q}<1$ every $1\le p\le m_i$ obeys $\sqrt{q}(1-\delta_{\mathrm{sheet},q})\le\sigma_p(C_{\mathrm{lead}})\le\sqrt{q}$, and Weyl's bound gives $|\sigma_p(X_C^{\mathrm{core}})-\sqrt{q}|\le\rho_{\mathrm{cons},q}$. Orthogonality $(X_C^{\mathrm{core}})^T\Delta X_C=0$ gives $\sigma_p(X_C^{\mathrm{core}})\le\sigma_p(X_C)\le\sigma_p(X_C^{\mathrm{core}})+\norm{\Delta X_C}_2$, proving \cref{eq:block-sv-amp}; summing $\sum_{\ell=1}^r\norm{x_\ell}_2^2$ as $\sum_{p=1}^{m_i}\sigma_p(X_C^{\mathrm{core}})^2+\norm{\Delta X_C}_F^2$ yields \cref{eq:block-energy}, while $\max_\ell\norm{x_\ell}_2\ge r^{-1/2}\norm{X_C}_F$ is at least $1-\rho_{\mathrm{cons},q}/\sqrt{q}$.

(iii)~For $\rho_{\mathrm{cons},q}<\sqrt{q}$, \cref{eq:block-sv-amp} and \cref{cor:svd-extract} give the $U_{m_i}$ bound, while $\sigma_{m_i}(X_C^{\mathrm{core}})>0$ gives $\dim\Lcal_{\mathrm{bright}}=\dim\mathcal{U}_{q,i}=m_i$ and $\dim\Lcal_{\mathrm{dark}}=\dim\Zcal_{q,i}$, equal to $(q-1)m_i$. Any unit $\psi=\Psi_C w\in\Lcal_{\mathrm{dark}}$ ($C_{\mathrm{lead}}w=-C_{\mathrm{tail}}w$) obeys $\norm{\Pi_{\mathcal{U}_{q,i}}\psi}_2=q^{-1/2}\norm{C_{\mathrm{tail}}w}_2$, at most $\sqrt{(m-q)/q}\,\tau_q$, and $\norm{(I-\Pi_{q,i})\psi}_2^2\le\delta_{\mathrm{sheet},q}$, so splitting $I-\Pi_{\Zcal_{q,i}}$ as $(I-\Pi_{q,i})+\Pi_{\mathcal{U}_{q,i}}$ gives $\norm{(I-\Pi_{\Zcal_{q,i}})\psi}_2^2\le\eps_C^2+(m/q)\tau_q^2$. Similarly, any unit $v=P_{q,i}\eta\in\mathcal{U}_{q,i}$ obeys $\norm{(I-\Psi_C\Psi_C^*)v}_2^2\le\delta_{\mathrm{sheet},q}$ and $\norm{\Pi_{\Lcal_{\mathrm{dark}}}v}_2\le\sqrt{(m-q)/q}\,\tau_q$, so splitting $I-\Pi_{\Lcal_{\mathrm{bright}}}$ as $(I-\Psi_C\Psi_C^*)+\Pi_{\Lcal_{\mathrm{dark}}}$ gives $\norm{(I-\Pi_{\Lcal_{\mathrm{bright}}})v}_2^2\le\eps_C^2+(m/q)\tau_q^2$. Equal-dimension gaps equate $\norm{\Pi_{\mathcal{X}}-\Pi_{\mathcal{Y}}}_2$ to $\norm{(I-\Pi_{\mathcal{Y}})\Pi_{\mathcal{X}}}_2$ and $\norm{(I-\Pi_{\mathcal{X}})\Pi_{\mathcal{Y}}}_2$, giving \cref{eq:block-subspace-align}.
\end{proof}

\section*{Acknowledgments}
The author thanks Anne Greenbaum for viewing an earlier draft of the manuscript. Portions of the literature checks, \LaTeX\ editing, proof auditing, Lean~4 formalization, figure formatting, and Python verification scripts were prepared with AI-tool assistance under the author's direction. The~author reviewed, verified, and takes full responsibility for all results, proofs, code, and reported data.

\paragraph{Code and data availability}
The complete source bundle, preserved floating-point trajectories, outward ball-arithmetic and exact-rational verification scripts, vector figure generators, regression tests, and SHA-256 manifest are archived at \url{https://github.com/lobpcg/math/tree/main/Inexact_Lanczos/Backward_error_improved}. An~accompanying \href{https://github.com/lobpcg/math/tree/main/Inexact_Lanczos/Backward_error_improved/lean_certificate}{Lean~4 formalization} (\texttt{lean\_certificate/}, checked in stock Mathlib with standard axioms only) verifies the isolated-band projector and Taylor identity of Remark~\ref{rem:ghost-birth}, the exact-norm equivalence, strict-slack specialization, and fixed-sheet spectral-density formula of \cref{cor:cont-spec}, and the variable-block continuation of \cref{thm:block-lift}, with scope notes in the repository.

\bibliographystyle{siamplain}
\bibliography{references}

\end{document}